\documentclass[12pt,a4paper]{article}
\usepackage[T1]{fontenc}
\usepackage{lmodern}
\usepackage[margin=26mm]{geometry}
\usepackage{amsmath,amssymb,amsthm}
\usepackage{microtype}
\usepackage{graphicx,xcolor,tikz}
\usetikzlibrary{arrows.meta,calc,positioning}
\usepackage{enumitem,booktabs,needspace,adjustbox}
\usepackage[font=small,labelfont=bf]{caption}
\usepackage[colorlinks=true,linkcolor=blue!45!black,citecolor=blue!45!black,urlcolor=blue!45!black]{hyperref}
\definecolor{ink}{HTML}{263445}
\definecolor{rust}{HTML}{A94732}
\definecolor{blue}{HTML}{2C5C9B}
\definecolor{teal}{HTML}{16796F}
\tikzset{
  rededge/.style={draw=rust,line width=1.1pt},
  blueedge/.style={draw=blue,line width=1.05pt,dashed},
  greenedge/.style={draw=teal,line width=1.35pt,densely dotted},
  pt/.style={circle,fill=ink,draw=ink,inner sep=1.65pt},
  hollow/.style={circle,fill=white,draw=ink,line width=.65pt,inner sep=1.9pt}
}
\newtheorem{theorem}{Theorem}[section]
\newtheorem{lemma}[theorem]{Lemma}
\newtheorem{proposition}[theorem]{Proposition}
\newtheorem{corollary}[theorem]{Corollary}
\newtheorem{conjecture}[theorem]{Conjecture}
\newtheorem{claim}{Claim}[section]
\newenvironment{claimproof}{\begin{proof}[Proof of the claim]}{\end{proof}}
\numberwithin{equation}{section}
\title{Perfect matchings in vertex-deleted graphs:\\finite bases and extremal growth\footnote{E-mail addresses: xiaolinghe99@163.com (X. He), flianglu@163.com (F. Lu),  zhanghp@lzu.edu.cn(H. Zhang), yaxianzhang@sicnu.edu.cn (Y. Zhang).} }
\author{ Xiaoling He $^1$, Fuliang Lu $^2$, Heping Zhang $^1$, Yaxian Zhang $^3$\\
\small {1. School of Mathematics and Statistics, Lanzhou University, Lanzhou, China}\\
\small {2. School of Mathematics and Statistics \&
Fujian Key Laboratory of}\\
{\small Granular Computing and Applications,
Minnan Normal University,}\\
{\small Zhangzhou, Fujian, China}\\
\small {3. School of Mathematical Sciences, Sichuan Normal University, Chengdu, China}
}
\date{}
\hypersetup{pdftitle={Perfect matchings in vertex-deleted graphs: finite bases and extremal growth}}

\begin{document}
\maketitle

\begin{abstract}
Lov\'asz asked whether graphs in which each of $t$ prescribed vertex deletions leaves a perfect matching have a finite basis, and whether the same property can be preserved in a conformal
subgraph of bounded cyclomatic number. We prove both conjectures.
Both are equivalent to bounding the number of vertices of degree at least three in a minimal support. A nine-vertex graph disproves the specific bound proposed by Lov\'asz and Plummer.

We determine the exact relations between the three extremal
functions for three deletion sets of size $s$. Let $h$ be the optimal
cyclomatic-number bound. The maximum number of vertices of degree
at least three in a minimal support is $2h+3s-2$. When the fixed
vertices are precisely the union of the deletion sets, the maximum
order of a basis graph is $2h+9s-2$. One graph attains all three
extrema. The same relations hold for bipartite graphs.

For each fixed $t\ge3$, all six functions grow as $s^{\alpha+o(1)}$.
We characterize $\alpha$ using three uniquely restricted matchings
in a bipartite graph and prove $\log_2 5\le\alpha\le3$.
We give explicit bounds for minimal supports and basis graphs
and apply them to matching-mimicking networks.

\end{abstract}

\section{Introduction}\label{sec:intro}

\noindent Suppose that each of $G-X_1,\ldots,G-X_t$ has a perfect
matching. How much of $G$ do we need to keep all $t$ matchings
possible? With two deletion sets a forest suffices. Choose one
matching for each deletion. On any cycle of their union the two
matchings alternate, so we can make them agree there. With three
sets a cycle may be necessary. In a triangle, deleting each vertex
in turn forces the opposite edge.

Lov\'asz asked whether finitely many graphs suffice to generate
all examples for fixed deletion sets and also asked for a bound
on the number of independent cycles needed. A conjecture of
Lov\'asz and Plummer concerns the number of vertices of degree
at least three. For three singleton deletions, the triangle with a path of length two
attached at each vertex gives the first example of a graph that
attains all three maxima. We will see why this construction extends
to deletion sets of arbitrary size.

\subsection{Three conjectures on vertex deletions}

Throughout, $s,t$ are positive integers. Graphs are finite and
loopless. Two parallel edges form a cycle of length two. The
empty graph has a perfect matching. For $Z\subseteq V(G)$, let
$G[Z]$ be the induced subgraph on $Z$, let $G-Z$ denote deletion
of $Z$, and let $G-z=G-\{z\}$. The sets $X_1,\ldots,X_t$ may
overlap or repeat.

A \emph{support} for $\mathcal X=(X_1,\ldots,X_t)$ in $G$ is a
spanning subgraph $H$ such that each $H-X_i$ has a perfect matching.
It is \emph{minimal} if deleting any edge destroys this property.
A minimal support is simple, since one of two parallel edges could
be deleted. We call a vertex of degree at least three a
\emph{branching vertex} and denote their number in $H$ by $n_{\ge3}(H)$.

Let $X$ be a fixed finite set containing every $X_i$, and assume
$|X_i|\le s$. Let $\mathcal K(X;\mathcal X)$ consist of the simple
graphs $G$ containing $X$ such that every $G-X_i$ has a perfect
matching. Isomorphisms between members of this class must fix
$X$ pointwise. Lov\'asz~\cite{L78} considered the following operations:
\begin{enumerate}[label=\rm(\arabic*),leftmargin=2.25em]
\item join two nonadjacent vertices by an edge;
\item subdivide an edge by two new vertices;
\item add a component isomorphic to $K_2$.
\end{enumerate}
Each operation preserves membership in $\mathcal K(X;\mathcal X)$.
For the second operation, replacing $ab$ by $auvb$ replaces $ab$
in a perfect matching by $au,vb$, or adds $uv$ when the matching
does not use $ab$.

Let $H\preceq_X G$ mean that $G$ can be obtained from $H$ by a sequence
of these operations, with the vertices of $X$ fixed. The minimal
members of $\mathcal K(X;\mathcal X)$ under $\preceq_X$ are its
\emph{basis graphs}. Every member lies above a basis graph, since
each operation increases the number of edges. Every basis graph
is a minimal support for its deletion sets. The converse need
not hold. Adding a disjoint $K_2$ outside $X$ preserves edge-minimality.

Lov\'asz proved that the bipartite members have a finite basis,
where the first operation is restricted to vertices in distinct
colour classes, and conjectured the general statement.
\begin{conjecture}[Lov\'asz, 1978, {\cite{L78}}]\label{conj:finite}
The class $\mathcal K(X;\mathcal X)$ has a finite basis.
\end{conjecture}

In the bipartite case, Lov\'asz also proved
$n_{\ge3}(H)\le s^3\binom t3$ for every minimal support $H$.
Lov\'asz and Plummer proposed the same bound without the
bipartiteness assumption.
\begin{conjecture}[Lov\'asz and Plummer, {\cite{LP}}]\label{conj:LP}
If $H$ is nonbipartite and is a minimal support for
$X_1,\ldots,X_t$, where $|X_i|\le s$, then
$n_{\ge3}(H)\le s^3\binom t3$.
\end{conjecture}

The third conjecture asks how many independent cycles are needed
to preserve the prescribed matchings. Let
$c(H)=|E(H)|-|V(H)|+\kappa(H)$ be the \emph{cyclomatic number}
of $H$, where $\kappa(H)$ counts all components, including isolated
vertices. A subgraph $H$ of $G$ is \emph{conformal}, or \emph{nice},
if $G-V(H)$ has a perfect matching.

\begin{conjecture}[Lov\'asz, 1983, {\cite{L}}]\label{conj:lovasz}
There is a function $h(s,t)$ such that whenever $X_1,\ldots,X_t$
are sets of $s$ vertices of $G$ and each $G-X_i$ has a perfect
matching, $G$ has a conformal subgraph $H$ containing
$\bigcup_i X_i$ with $c(H)\le h(s,t)$ and a perfect matching
in each $H-X_i$.
\end{conjecture}

\subsection{How the conjectures are related}

\noindent The two conjectures of Lov\'asz are equivalent as existence
statements. The conjecture of Lov\'asz and Plummer goes further
by prescribing a particular bound.

\begin{proposition}\label{prop:relations}
The following statements are equivalent.
\begin{enumerate}[label=\rm(\roman*),leftmargin=2.25em]
\item For each fixed $X$ and $\mathcal X$, the class
$\mathcal K(X;\mathcal X)$ has a finite basis
(Conjecture~\ref{conj:finite}).
\item There is a function of $s,t$ bounding $n_{\ge3}(H)$ for
every minimal support $H$ with $|X_i|\le s$.
\item The cyclomatic number can be bounded as in
Conjecture~\ref{conj:lovasz}.
\end{enumerate}
\end{proposition}
\begin{proof}
Let $Y=\bigcup_iX_i$. For fixed deletion sets, the finite-basis
criterion proved in Lemma~\ref{lem:basis} says
that the basis is finite exactly when the number of branching
vertices in minimal supports is bounded. To pass from (i) to (ii),
take $X=Y$. Since $|Y|\le st$, only finitely many families occur
up to relabelling. Conversely, the bound in (ii) applies also
when the fixed set $X$ contains extra vertices. This proves
the equivalence of (i) and (ii).

Every support is conformal. Conversely, adding a perfect matching
of $G-V(H)$ to a conformal subgraph $H$ as in
Conjecture~\ref{conj:lovasz} gives a support with the same
cyclomatic number. Deleting edges cannot increase this number.
Also, a minimal support has no proper spanning subgraph that is
a support. Thus (iii) is equivalent to bounding $c(H)$ for all
minimal supports with $|X_i|=s$.

For this last bound we may allow $|X_i|\le s$. Indeed, if a
support exists, all $|X_i|$ have the same parity. Let
$\rho=\max_i |X_i|$. For each $i$ add $(\rho-|X_i|)/2$ disjoint
copies of $K_2$ on fresh vertices and include their ends in
$X_i$ alone. All enlarged sets have size $\rho$. The new edges
are forced for every other index, so minimality is preserved, as
is $c(H)$. If $\rho=0$, a minimal support is already a matching.
Taking the maximum of the bounds for $1\le\rho\le s$ suffices.

It remains to compare the two counts in a minimal support $H$.
The union of one perfect matching for each deletion is all of $H$,
so $\Delta(H)\le t$. A component missing $Y$ is a single edge,
since we can use one matching there for every deletion.
The remaining components number at most $|Y|$. The degree sum
formula gives
\[
 2c(H)\le 2|Y|+\max\{t-2,0\}\,n_{\ge3}(H).
\]
For the reverse estimate, any leaf outside $Y$ must use its
only edge after every deletion. No other edge at its neighbour
can then be needed. Hence such a leaf lies in a $K_2$ component.
Ignore isolated vertices and $K_2$ components, which contribute
to neither count. All remaining leaves lie in $Y$. Summing
$\deg_H(v)-2$ over the remaining components gives
\[
 n_{\ge3}(H)\le 2c(H)+|Y|.
\]
Since $|Y|\le st$, (ii) and (iii) are equivalent.
\end{proof}

By the bipartite bound of Lov\'asz, Conjecture~\ref{conj:LP}
would give (ii) with $s^3\binom t3$. A triangle with three
pendant paths of length two disproves this estimate. Attach one
path to each vertex of the triangle
and take the three new leaves as singleton deletion sets
(Figure~\ref{fig:example}). The resulting minimal support has three
branching vertices, whereas the proposed bound is one.
Each deletion leaves a unique perfect matching, as shown in
Subsection~\ref{sec:singletons}.

Theorem~\ref{thm:sets} below gives a bound as in (ii). Hence
Proposition~\ref{prop:relations} settles both conjectures of
Lov\'asz. The example above shows why the numerical bound in
Conjecture~\ref{conj:LP} requires a separate answer.

\subsection{Three extremal problems}

\noindent How large can the three parameters in
Proposition~\ref{prop:relations} be? In this subsection take
$X=\bigcup_i X_i$ and allow both the graph and the deletion sets
to vary. This choice of $X$ is essential when maximizing the order
of a basis graph. Otherwise we could add arbitrarily many disjoint
edges, fixing one new end of each, without losing minimality in the
basis order.

Let $h(s,t)$ be the least bound in Conjecture~\ref{conj:lovasz}.
For sets of size at most $s$, let $z(s,t)$ be the largest number
of branching vertices in a minimal support and let $v(s,t)$ be the
largest order of a basis graph. The subscript $\mathrm{bip}$ restricts
each problem to bipartite graphs.

\begin{theorem}[Three extremal problems]\label{thm:extrema}
For every positive integer $s$,
\[
 z(s,3)=2h(s,3)+3s-2,\qquad v(s,3)=z(s,3)+6s.
\]
The same identities hold for $h_{\rm bip},z_{\rm bip},v_{\rm bip}$.
In each graph class a single graph attains all three extrema with
three pairwise disjoint deletion sets of size $s$.
\end{theorem}

The nine-vertex graph in Figure~\ref{fig:example} illustrates the construction.
The triangle accounts for one independent cycle. Attaching a path
of length two to each of its vertices gives three branching vertices
and six new vertices. In the general construction, each of three
matchings misses $s$ vertices. For each matching we attach a path
of length two at every vertex it misses, using fresh vertices on
every path. These $3s$ paths add $6s$ vertices without creating a
cycle. The original vertices all have degree three in the resulting graph.

Odd cycles can make a substantial difference. Theorem~\ref{thm:exact}
gives
\[
 h(s,3)\ge 2h_{\rm bip}(s,3)+\lceil 3s/2\rceil-1.
\]
Yet the growth exponent of all three functions is unchanged if
we restrict the graphs to be bipartite. This holds for any fixed
number of sets greater than two.

A matching is \emph{uniquely restricted} if no other matching
covers precisely the same vertices~\cite{GHL}; equivalently, it
is the unique perfect matching of the subgraph induced by its ends.
To describe the exponent, for a positive integer $q$ let $A(q)$
be the maximum order of a bipartite graph $G$ with parts $L,R$
satisfying the following conditions:
\begin{enumerate}[label=\rm(\roman*),leftmargin=2.25em]
\item $|L|-|R|=q$ and every vertex of $R$ has degree three;
\item $G$ has a proper edge-colouring with colours $1,2,3$ such
that each colour class is uniquely restricted.
\end{enumerate}
Isolated vertices and disconnected graphs are allowed. Each colour
covers $R$ and misses exactly $q$ vertices in $L$.
The finiteness of $A(q)$ follows from Lemma~\ref{lem:A}.
\begin{theorem}\label{thm:growth}
For every fixed integer $t\ge3$ and every
$g\in\{h,z,v,h_{\rm bip},z_{\rm bip},v_{\rm bip}\}$,
\[
 \lim_{s\to\infty}\frac{\log g(s,t)}{\log s}
 =\alpha,\qquad
 \alpha=\sup_{\substack{a\in\mathbb Z\\a\ge2}}\log_a A(a).
\]
Moreover, $2.3<\log_2 5\le\alpha\le3$.
\end{theorem}

The common exponent follows from two structural comparisons and
a product construction. A graph representing three matchings can
be converted, after contracting triangles, to a graph counted by
$A(q)$ with $q\le7s$. Conversely, the vertices missed by the colour
classes in a graph attaining $A(s)$ prescribe deletion sets that
force every edge. The inequality $A(ab)\ge A(a)A(b)$ then gives
the existence of the exponent. Two recursive constructions yield
$\alpha\ge\log_2 5$. Counting triples of two-colour paths gives
$A(s)\le s^3$; a more detailed count shows
$s^3-A(s)=\Omega(s^{5/2})$.

\subsection{Bounds for minimal supports and basis graphs}

\noindent The common exponent describes growth for fixed $t$. We also give
bounds valid for every $s,t$, allowing $X$ to contain vertices outside
the deletion sets. To do this we count triples of edges at each
branching vertex. Let
\[
 b(H)=\sum_{v\in V(H)}\binom{\deg_H(v)}3.
\]
Every branching vertex contributes at least one triple, so
$n_{\ge3}(H)\le b(H)$. The next theorem bounds $b(H)$ and
twice the cyclomatic number by the same expression.

\begin{theorem}\label{thm:sets}
Let $X_1,\ldots,X_t$ be sets of at most $s$ vertices of $G$ such
that each $G-X_i$ has a perfect matching. Every minimal support
$H$ for these sets satisfies
\[
 \max\{2c(H),b(H)\}\le
 \binom t3\left(6s^3+48(s-1)\log_2(4s)\right).
\]
If $G$ is bipartite, then
$\max\{2c(H),b(H)\}\le\binom t3s^3$.
\end{theorem}

In particular, choosing a minimal support proves
Conjecture~\ref{conj:lovasz} with
$h(s,t)\le\binom t3(3s^3+24(s-1)\log_2(4s))$.
For a basis graph, Lemma~\ref{lem:basis} bounds the order by
$2|X|-\rho+2n_{\ge3}(H)$, where $\rho=\max_i|X_i|$.
Combining these estimates gives the following finite-basis theorem.

\begin{theorem}\label{thm:basis}
The class $\mathcal K(X;\mathcal X)$ has a finite basis. Every
basis graph $H$ satisfies
\[
 |V(H)|\le2|X|-\rho+
 \binom t3\left(12s^3+96(s-1)\log_2(4s)\right).
\]
\end{theorem}

For singleton deletion sets we prove the sharp bound
$b(H)\le3\binom t3$ in Corollary~\ref{cor:singleton}.
The counterexample to Conjecture~\ref{conj:LP}
also attains the maximum order of a basis graph for the three
singleton subsets of $X=\{x_1,x_2,x_3\}$. We include the proof
of uniqueness in Corollary~\ref{cor:nine}.

\subsection{Two uses of three matchings}

\noindent The proof starts with the same observation for all three
questions. Each edge of a minimal support belongs to every perfect
matching for at least one prescribed deletion. At a branching
vertex, three incident edges require three different deletions.
This reduces the count to three matchings in Section~\ref{sec:reduction}.

In Section~\ref{sec:colours} we use bridges in unique perfect
matchings to build rooted forests. The forests serve two purposes.
\begin{itemize}[leftmargin=1.7em]
\item For the explicit bounds, Section~\ref{sec:count} uses the
forests to count common vertices of three two-colour paths. This
proves Theorem~\ref{thm:sets}. The finite-basis criterion then
gives Theorem~\ref{thm:basis}.
\item For the growth exponent, the forests give a comparison
with bipartite graphs. Section~\ref{sec:exact} combines this
comparison with a product construction and the exact formulas
of Theorem~\ref{thm:extrema} to prove Theorem~\ref{thm:growth}.
This argument
does not require the full path count of Section~\ref{sec:count}.
\end{itemize}

Section~\ref{sec:mimic} applies the path count to matching-mimicking
networks. Such a network preserves exactly which sets of terminals
can be deleted to leave a perfect matching. Eppstein and
Vazirani~\cite{EV} asked for an explicit size bound. We obtain
$O(k^3 8^k)$ vertices for $k$ terminals. Appendix~\ref{sec:absent}
bounds the number of path triples with no common vertex.
Appendix~\ref{sec:special} treats deletion sets that are the ends
of prescribed edges.

\section{Minimal supports and three matchings}\label{sec:reduction}

\noindent We count vertices of degree three in supports for triples
of sets. A cycle component explains why we also need vertices of degree two.

Let $[t]=\{1,\ldots,t\}$ and $x_+=\max\{x,0\}$. A triple $I$ is a
three-element subset of $[t]$. Let $Y_I=\bigcup_{i\in I}X_i$ and
$Y=Y_{[t]}$. Let $y_I$ count the vertices in exactly one or two of
the three sets indexed by $I$.
Let $H$ be a minimal support in $G$. An edge is \emph{forced} for
$i$ if it lies in every perfect matching of $H-X_i$. Each edge
is forced for some index, or we could delete it. Hence for
\emph{any} perfect matchings $M_i$ of $H-X_i$,
\begin{equation}\label{eq:union}
                  E(H)=\bigcup_{i=1}^t M_i .
\end{equation}
Assign each edge an index for which it is forced. Incident edges
receive distinct indices, since no matching contains both.

For three sets the maximum degree is at most three. Let $W(G,Z)$
consist of the vertices of degree three in $G$ and those of degree
two in $G$ that belong to $Z$.

\begin{lemma}\label{lem:triples}
Let $H$ be a minimal support in $G$. For each triple $I$, let $H_I$
be a minimal support in $H$ for the sets indexed by $I$. Then
\[
          \max\{2c(H),b(H)\}\le\sum_{|I|=3}|W(H_I,Y_I)|.
\]
\end{lemma}
\begin{proof}
We first count triples of incident edges.
For every $v\in V(H)$ let $q=\deg_H(v)$ and let $w(v)$ count
the triples $I$ with $v\in W(H_I,Y_I)$. An edge assigned an index
$i\in I$ belongs to $H_I$, since a perfect matching of $H_I-X_i$
is also one of $H-X_i$. Thus each triple of edges at $v$ gives
a distinct triple $I$ with $\deg_{H_I}(v)=3$. Hence
$w(v)\ge\binom q3$. Summing over all vertices proves the bound on $b(H)$.

For $c(H)$, take a component $J$ containing a cycle.
If $|V(J)\cap Y|\le1$, all $X_i\cap V(J)$ coincide by parity.
Using the same matching in $J$ for every $i$ then contradicts
\eqref{eq:union}. Thus $|V(J)\cap Y|\ge2$.

If $v\in X_j$ and $q\ge2$, take $j$ and the indices of two edges
at $v$. Neither index is $j$. Both edges survive in $H_I$, and
the matching for $j$ misses $v$. By~\eqref{eq:union} applied to
$H_I$, the degree of $v$ there is exactly two. This gives one
further contribution.

Since $\binom q3\ge q-2$, we have $w(v)\ge q-2$ for all $v$ and
$w(v)\ge q-1$ for $v\in Y$, including leaves. Summing over $J$ gives $\sum_{v\in V(J)}w(v)\ge
2c(J)-2+|V(J)\cap Y|\ge 2c(J)$. Now sum over all such $J$.
\end{proof}

\subsection{The graph associated with three matchings}

\noindent For three sets, let $Y=X_1\cup X_2\cup X_3$.
An edge-colouring is \emph{proper} if incident edges have distinct
colours. An even cycle is \emph{$i$-alternating} if its edges alternate
between colour $i$ and colours other than $i$. The latter may vary.
We require
\begin{equation}\label{eq:noalt}
   \text{there is no $i$-alternating cycle for any }i\in\{1,2,3\}.
\end{equation}
For a proper three-edge-colouring of $G$ let $d_i(G)$ count the
vertices missing colour $i$ and let $d(G)=\sum_i d_i(G)=3|V(G)|-2|E(G)|$. We omit the argument
when it is clear. Let $\triangle$ denote symmetric difference.

In a proper colouring satisfying~\eqref{eq:noalt}, the edges of any two colours $i,j$ form a forest of maximum
degree two. Call its components, including
isolated vertices, the \emph{$ij$-paths}. Let $p_{ij}$ count them
and let $p_i=p_{jk}$ when $\{i,j,k\}=\{1,2,3\}$. Since colour $i$
has $(|V(G)|-d_i)/2$ edges, counting vertices minus edges gives
\begin{equation}\label{eq:paths}
 p_{ij}=(d_i+d_j)/2,\qquad p_1+p_2+p_3=d,\qquad d_i=d-2p_i .
\end{equation}

\begin{lemma}\label{lem:core}
Let $H$ be a minimal support in $G$ for $X_1,X_2,X_3$. There is a properly
three-edge-coloured graph $C$ satisfying \eqref{eq:noalt} such that
\[
 V(C)=W(H,Y),\qquad d(C)\le |Y|-|X_1\cap X_2\cap X_3|,\qquad
 2p_{ij}(C)\le |X_i\triangle X_j|\quad (i\ne j).
\]
Moreover $c(C)=c(H)$, and $C$ is bipartite if $H$ is.
\end{lemma}
\begin{proof}
Choose the $M_i$ as in \eqref{eq:union}. Label each edge $e$ by
$\{i:e\in M_i\}$. The labels at $v$ partition $\{i:v\notin X_i\}$.
Thus at each vertex of $W(H,Y)$ they are distinct singletons,
and each degree-two vertex there belongs to just one $X_i$.

Set $V(C)=W(H,Y)$. From each vertex of $C$ follow every incident
edge through vertices of degree two outside $Y$, stopping at
a vertex of $C$ or a leaf.

Starting with $\{i\}$, the labels alternate between $\{i\}$ and
its complement in $\{1,2,3\}$. If the walk ends in $V(C)$ its last
label is again $\{i\}$, so it cannot return to its starting vertex.
Replace each such path once by an edge of colour $i$
(Figure~\ref{fig:chain}). These are all the edges of $C$. The
colouring is proper, and the paths have odd length, so any
bipartition of $H$ restricts to one of $C$.

\begin{figure}[ht]
\centering
\begin{adjustbox}{max width=\linewidth}
\begin{tikzpicture}[x=1cm,y=1cm,font=\small]
\draw[rededge] (0,0)--node[above=2pt]{$\{1\}$}(1.35,0);
\draw[blueedge] (1.35,0)--node[above=2pt]{$\{2,3\}$}(3,0);
\draw[rededge] (3,0)--node[above=2pt]{$\{1\}$}(4.35,0);
\draw[blueedge] (4.35,0)--node[above=2pt]{$\{2,3\}$}(6,0);
\draw[rededge] (6,0)--node[above=2pt]{$\{1\}$}(7.35,0);
\foreach \x in {1.35,3,4.35,6}\node[hollow] at (\x,0){};
\draw[ink,thick,-{Stealth[length=6pt]}] (8,.04)--(9.35,.04);
\draw[rededge] (10,0)--node[above=2pt]{colour $1$}(12.5,0);
\foreach \x/\t in {0/u,7.35/v,10/u,12.5/v}{
 \node[pt] at (\x,0){};
 \node[below=2pt] at (\x,0){$\t$};
}
\end{tikzpicture}
\end{adjustbox}
\caption{The end edges belong to $M_1$, so the path gives an edge
of colour $1$. Both $M_2$ and $M_3$ use the second and fourth edges.}
\label{fig:chain}
\end{figure}
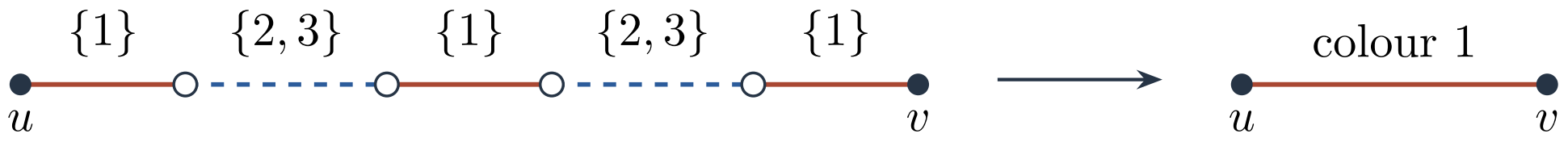

The paths ending at leaves do not affect $c(H)$. A component
disjoint from $W(H,Y)$ cannot contain a cycle. It would be a cycle
disjoint from $Y$, where one perfect matching suffices for all
three sets. Thus $c(C)=c(H)$.

An $i$-alternating cycle in $C$ would expand to an alternating
cycle for $M_i$ in $H-X_i$. Indeed, each vertex on the cycle
sees colour $i$, and the paths have disjoint interiors outside $Y$.
On a path of colour $i$, $M_i$ uses the odd-numbered edges,
and on any other path it uses the even-numbered edges. Switching
$M_i$ on the cycle would leave an edge labelled $\{i\}$ uncovered
by all three matchings, contrary to~\eqref{eq:union}.

Fix $i\ne j$. In $M_i\triangle M_j$ the vertices of degree one
are exactly those in $X_i\triangle X_j$. Every vertex of $C$ meets this symmetric
difference, since it has at least two distinct singleton labels.
Between consecutive vertices of $C$ on a component, all internal
vertices have degree two in $H$ and lie outside $Y$. Thus this
segment shortens to an edge of colour $i$ or $j$. Conversely,
every such edge expands entirely in $M_i\triangle M_j$.

A cycle of the symmetric difference meeting $C$ would therefore
give a two-colour cycle in $C$. Thus each component meeting $C$
is a path and gives exactly one $ij$-path, possibly a single
vertex. The original paths have distinct ends in $X_i\triangle X_j$. This proves $2p_{ij}(C)\le |X_i\triangle X_j|$. Summing
over the three pairs gives the bound on $d(C)$ by~\eqref{eq:paths},
since each vertex of $Y$ outside the triple intersection is counted
twice on the right.
\end{proof}

\subsection{Three paths determine a vertex in a bipartite graph}

\noindent For a bipartite graph with parts $L,R$, let $D_i$ direct colour
$i$ from $L$ to $R$ and the other colours from $R$ to $L$.
A cycle is directed in $D_i$ exactly when it is $i$-alternating.
Thus~\eqref{eq:noalt} holds if and only if all three $D_i$ are acyclic.

\begin{lemma}\label{lem:bip}
In a bipartite graph $G$ satisfying \eqref{eq:noalt} with a proper three-edge-colouring,
no two distinct vertices lie on the same three
two-colour paths. In particular, $|V(G)|\le p_{12}p_{13}p_{23}$.
\end{lemma}
\begin{proof}
Take a topological order of each $D_i$, so all its edges point
forward. A $12$-path is directed in $D_1$ and reversed in $D_2$.
Thus two vertices on it must occur in opposite orders in the
first two lists. The $13$- and $23$-paths give the same conclusion
for the other two pairs of lists. Two vertices cannot appear
in opposite orders in every pair of three lists.
\end{proof}

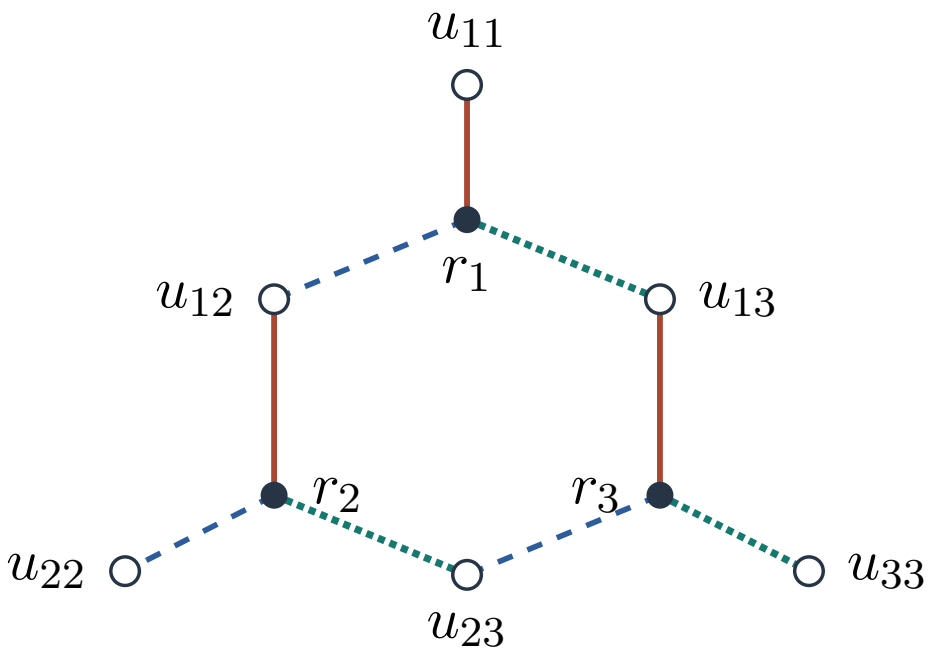
\begin{figure}[ht]
\centering
\begin{adjustbox}{max width=\linewidth}
\begin{tikzpicture}[font=\small,x=.88cm,y=.81cm]
\foreach \u/\x/\y in {a/0/1.45,b/-1.45/-.8,c/1.45/-.8,d/-1.45/.8,e/0/-1.45,f/1.45/.8,g/0/2.55,h/-2.57/-1.42,i/2.57/-1.42}
 \coordinate (\u) at (\x,\y);
\draw[rededge] (a)--(g) (b)--(d) (c)--(f);
\draw[blueedge] (a)--(d) (b)--(h) (c)--(e);
\draw[greenedge] (a)--(f) (c)--(i) (b)--(e);
\foreach \u in {a,b,c}\node[pt] at (\u){};
\foreach \u in {d,e,f,g,h,i}\node[hollow] at (\u){};
\foreach \u/\t/\p in {a/1/below,b/2/right,c/3/left}
 \node[\p=3pt] at (\u){$r_{\t}$};
\foreach \u/\t/\p in {d/12/left,e/23/below,f/13/right,g/11/above,h/22/left,i/33/right}
 \node[\p=3pt] at (\u){$u_{\t}$};
\node[right,align=left,font=\small] at (4.05,.48) {
  \begin{tabular}{@{}ll@{}}
  Colours & Path through $r_1$\\[4pt]
  $1,2$ & $u_{11}\;r_1\;u_{12}\;r_2\;u_{22}$\\[2pt]
  $1,3$ & $u_{11}\;r_1\;u_{13}\;r_3\;u_{33}$\\[2pt]
  $2,3$ & $u_{12}\;r_1\;u_{13}$
  \end{tabular}};
\end{tikzpicture}
\end{adjustbox}
\caption{Three paths determine $r_1$. The hollow vertices form
the left part. Solid, dashed and dotted edges have colours
1, 2 and 3, respectively.}
\label{fig:hexaged}
\end{figure}

For example, in Figure~\ref{fig:hexaged} the first two paths still
have two common vertices, $r_1$ and $u_{11}$. The third path
rules out $u_{11}$. In this example each colour is missing at
three vertices on the left. The only cycle has two edges of
each colour, so it cannot alternate with any one colour.

For each triple $I$ apply Lemma~\ref{lem:core} to $H_I$, calling
the resulting graph $C_I$. If $|X_i|\le s$ then $|X_i\triangle X_j|\le2s$.
Together with Lemma~\ref{lem:triples} this gives
\begin{equation}\label{eq:reduction}
  \max\{2c(H),b(H)\}\le\sum_{|I|=3}|V(C_I)|,\qquad
  d(C_I)\le y_I\le3s,\qquad p_{ij}(C_I)\le s .
\end{equation}
For bipartite $G$, Lemma~\ref{lem:bip} gives $|V(C_I)|\le s^3$,
as required in Theorem~\ref{thm:sets}.

\section{Three-coloured graphs and bridge forests}\label{sec:colours}

\noindent The three vertices of a triangle lie on the same three
two-colour paths. We first contract all triangles. We then use
matching bridges to divide the vertices into two parts with few
edges inside either part. Deleting these edges and adding leaves
will give a graph of the kind used to define $A(q)$.

Throughout this section $G$ is nonempty, its colouring is proper
and \eqref{eq:noalt} holds. Let $d=d(G)$. In a proper colouring,
\eqref{eq:noalt} says exactly that each colour is the unique perfect
matching on its ends. A switch on an alternating cycle gives another
matching, and two different perfect matchings give an alternating
cycle in their symmetric difference.

\subsection{Contraction of triangles}\label{sec:contract}
\noindent Parallel edges would form an
alternating two-cycle. Contract a triangle to $w$, discarding its
three edges. The external edges have distinct colours, so the
colouring remains proper. Each $d_i$ is unchanged, since we lose
two vertices and one edge of each colour.

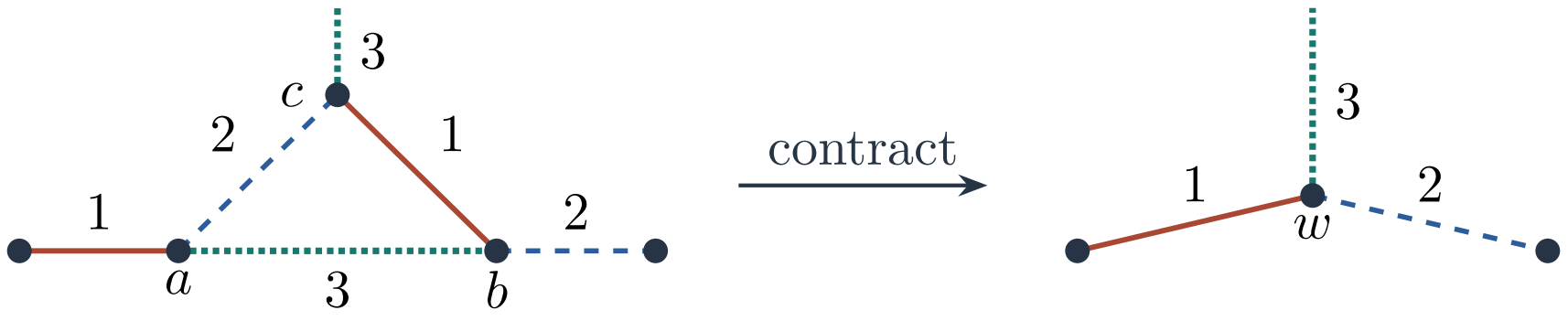
\begin{figure}[ht]
\centering
\begin{adjustbox}{max width=\linewidth}
\begin{tikzpicture}[x=1cm,y=1cm,font=\small,yscale=.91]
\coordinate (a) at (0,0);
\coordinate (b) at (2.3,0);
\coordinate (c) at (1.15,1.24);
\coordinate (l) at (-1.15,0);
\coordinate (r) at (3.45,0);
\draw[rededge] (l)--node[above]{$1$}(a);
\draw[blueedge] (b)--node[above]{$2$}(r);
\draw[greenedge] (a)--node[below]{$3$}(b);
\draw[blueedge] (a)--node[above left]{$2$}(c);
\draw[rededge] (c)--node[above right]{$1$}(b);
\draw[greenedge] (c)--node[right]{$3$}++(0,.69);
\foreach \z in {l,a,b,c,r}\node[pt] at (\z) {};
\node[below] at (a) {$a$};\node[below] at (b) {$b$};
\node[left=3pt] at (c) {$c$};
\draw[-{Stealth[length=6pt]},ink,thick] (4.05,.52)--node[above]{contract}(5.85,.52);
\coordinate (s) at (6.5,0);
\coordinate (t) at (8.2,.44);
\coordinate (u) at (9.9,0);
\draw[rededge] (s)--node[above]{$1$}(t);
\draw[blueedge] (t)--node[above]{$2$}(u);
\draw[greenedge] (t)--node[right]{$3$}++(0,1.49);
\foreach \z in {s,t,u}\node[pt] at (\z) {};
\node[below] at (t) {$w$};
\end{tikzpicture}
\end{adjustbox}
\caption{A passage of colours $1,2$ through $w$ lifts through $a,c,b$.
A new triangle through $w$ would give an alternating
four-cycle using the direct edge $ab$. External edges may be absent.}
\label{fig:triangle}
\end{figure}

Suppose a new alternating cycle uses colours $1,2$ at $w$,
after renaming the colours. It alternates in colour 1 or 2.
Replacing $w$ by $a,c,b$ in Figure~\ref{fig:triangle} replaces
$1,2$ by $1,2,1,2$ and preserves this alternation. This contradicts
\eqref{eq:noalt} and also rules out new parallel edges. A new
triangle using colours $1,2$ at $w$ would have third edge of
colour 3. Using $ab$ instead gives a $3$-alternating cycle
of colours $1,3,2,3$ in $G$.

Two triangles sharing a vertex would share an edge by the degree
bound, so contracting one would give parallel edges. Thus the
$\tau$ triangles are disjoint, and no new ones arise. Contracting
all of them gives a triangle-free graph $G_0$ of order $n$ with
$d(G_0)=d$ and
\begin{equation}\label{eq:restore}
                     |V(G)|=n+2\tau .
\end{equation}

Let $T$ be the $\tau$ vertices of $G_0$ obtained by contraction.
For distinct colours $i,j,k$, add to the $ij$-paths in $G_0$ all
edges of colour $k$ with both ends in $T$. The resulting graph is
still a forest. Indeed, on a cycle every vertex outside $T$ would
use colours $i,j$. At a vertex of $T$ where one of the two edges
has colour $i$, lift the cycle through two triangle edges as in
Figure~\ref{fig:triangle}. Where the colours are $j,k$, use the
single triangle edge of colour $i$ between the two attachment
points. Since the triangles are disjoint, this gives an
$i$-alternating cycle in $G$.

Each added edge joins two components, so we add at most $p_{ij}-1$.
Summing over $k$ gives $|E(G_0[T])|\le d-3$. At most $d$ colours
are missing in $T$, counted with multiplicity, and at most
$3(n-\tau)$ edges leave $T$. Thus
\[
 3\tau-d\le\sum_{v\in T}\deg_{G_0}(v)
     \le 2(d-3)+3(n-\tau).
\]
Together with~\eqref{eq:restore} this gives $|V(G)|\le2n+d-2$.

\subsection{A forest whose vertices are matching edges}\label{sec:forests}

\noindent Let $G'$ be $G$ or $G_0$. Both have the same $p_i$ by
\eqref{eq:paths}. Fix a colour $i$ and call it red.

\begin{theorem}[Kotzig {\cite{K,N}}]\label{thm:kotzig}
Let $G$ be a nonempty connected graph with a unique perfect matching
$M$. Some edge $e\in M$ is a bridge, that is, $G-e$ is disconnected.
\end{theorem}

Attach a leaf by a red edge at each vertex missing red. The red
edges form a perfect matching of the resulting graph $\widehat G_i$.
It is unique, since an alternating cycle would avoid the leaves
and violate~\eqref{eq:noalt} in $G'$.

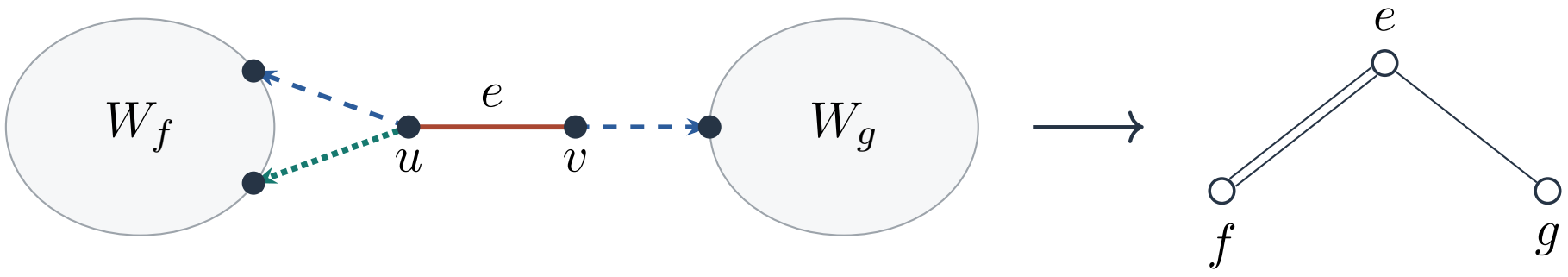
\begin{figure}[ht]
\centering
\begin{adjustbox}{max width=\linewidth}
\begin{tikzpicture}[font=\small]
\draw[fill=ink!4,draw=ink!45] (-2.7,0) ellipse (1.03 and .83);
\draw[fill=ink!4,draw=ink!45] (2.7,0) ellipse (1.03 and .83);
\node at (-2.7,0) {$W_f$};
\node at (2.7,0) {$W_g$};
\draw[rededge] (-.64,0)--node[above]{$e$}(.64,0);
\draw[blueedge,-{Stealth[length=5pt]}] (-.64,0)--(-1.83,.43);
\draw[blueedge,-{Stealth[length=5pt]}] (.64,0)--(1.67,0);
\draw[greenedge,-{Stealth[length=5pt]}] (-.64,0)--(-1.83,-.43);
\foreach \x/\y in {-.64/0,.64/0,-1.83/.43,-1.83/-.43,1.67/0}\node[pt] at (\x,\y){};
\node[below] at (-.64,-.03) {$u$};
\node[below] at (.64,-.03) {$v$};
\draw[->,ink,thick] (4.15,0)--(5,0);
\node[hollow,label=above:{$e$}] (e) at (6.85,.49){};
\node[hollow,label=below:{$f$}] (f) at (5.6,-.49){};
\node[hollow,label=below:{$g$}] (g) at (8.1,-.49){};
\draw[ink,double, double distance=1.7pt] (e)--(f);
\draw[ink] (e)--(g);
\end{tikzpicture}
\end{adjustbox}
\caption{Deleting the ends of the red bridge $e$ leaves two
components. The link to $W_f$ is double and the link to $W_g$
is single. Both $u$ and $v$ have a later neighbour and go on the left.}
\label{fig:forest}
\end{figure}

By Theorem~\ref{thm:kotzig}, in each component choose a red bridge
$e=uv$ as root and delete $u,v$. The red matching remains unique
in each new component, since any other choice would extend to
a second perfect matching before deletion. Recurse in each new
component, making its root a child of $e$. This gives a rooted
forest $\mathcal T_i$ on the red edges. Let $W_e$ be the component
in which $e$ was chosen. The bridge property is needed only in $W_e$.
The vertices of $W_e$ are the ends of the red edges in the subtree
rooted at $e$ (Figure~\ref{fig:forest}).

For each child $f$ of $e=uv$, all edges from $\{u,v\}$ to $W_f$
meet the same end of $e$, or a path through $W_f$ would bypass $e$.
By connectivity and proper colouring there are one or two such
edges. We call the link from $e$ to $f$ \emph{single} or \emph{double},
respectively. An edge of a link may end anywhere in $W_f$.

Let $S_i$ count single links and $\ell_i$ roots. If the forest
has $m$ nodes, it has $m-\ell_i$ links. Each nonred edge belongs to
exactly one link, determined when its first end is deleted. Thus
$\widehat G_i$ has $2m$ vertices, $m$ red edges and
$2(m-\ell_i)-S_i$ nonred edges. Each new leaf increases the total
number of missing colours by one. Hence
\begin{equation}\label{eq:links}
  4\ell_i+2S_i=d(\widehat G_i)=d+d_i=2(d-p_i).
\end{equation}
In particular $d-p_i\ge2$, so $d\ge3$ as $p_i\ge1$.

\subsection{Choosing the two parts}

\noindent To count the leaves needed later, we keep track of the colours
of the edges inside each part.

\begin{lemma}\label{lem:partition}
Let $G$ be a nonempty triangle-free graph with a proper
three-edge-colouring satisfying \eqref{eq:noalt}. Call a colour
$i$ with minimum $d_i$ red. There is a partition $L,R$ of $V(G)$ with the following properties.
Every edge inside $R$ is red, and at most $(2d/3-3)_+$ red edges
lie inside $L$. In total at most $2d-5$ edges lie within the parts.
\end{lemma}
\begin{proof}
Form the forest on the red edges of $\widehat G_i$ as above.
Let $S=S_i$ and $\ell=\ell_i$. By~\eqref{eq:links},
\[
             S=(d+d_i)/2-2\ell\le 2d/3-2\ell .
\]
Direct each nonred edge towards the end deleted later. Put each
vertex with an outgoing edge in $L$ and every other vertex in $R$.
In particular, no nonred edge lies inside $R$.

A red edge inside $L$ has children at both ends, hence at least
two children. A red edge inside $R$ has none. Each nonroot leaf
has a single incoming link, since a double link would form a
triangle. Thus there are at most $S+\ell$ leaves. A rooted tree
with $a$ leaves has at most $a-1$ vertices with two or more
children, by summing the numbers of children. Applying this to
the nontrivial trees gives at most $(S-1)_+\le(2d/3-3)_+$ red
edges inside $L$.

At the head of a nonred edge inside $L$ there is room for just
one outgoing nonred edge. It forms a single link. Distinct heads
give distinct links, and each such head has just one incoming
nonred edge. Hence at most $S$ nonred edges lie inside $L$.
Altogether at most $3S+\ell\le2d-5\ell$ edges lie within the
parts. Restrict the partition to $V(G)$.
\end{proof}

\subsection{Making one side have degree three}

\begin{lemma}\label{lem:A}
The function $A$ is nondecreasing and $q^2\le A(q)\le q^3$.
\end{lemma}
\begin{proof}
Adding an isolated left vertex gives monotonicity. Since $d_i=q$
for all $i$, the upper bound follows from \eqref{eq:paths} and
Lemma~\ref{lem:bip}. For the lower bound let $L,R$ be the sets
of nonnegative integer triples with coordinate sums $q-1,q-2$,
respectively. For each $y\in R$ join $y$ to $y+e_i$ in colour $i$,
where $e_i$ is the $i$th unit vector. This is a proper colouring,
and every two steps in $D_i$ from $L$ to $L$ decrease coordinate $i$.
The parts have sizes $\binom{q+1}2$ and $\binom q2$.
\end{proof}

\begin{lemma}\label{lem:toA}
Let $G$ be a nonempty properly three-edge-coloured graph satisfying
\eqref{eq:noalt} with $d(G)\le3s$. Then $|V(G)|\le2A(Q(s))$, where
$Q(s)=\max\{3s,7s-6\}$.
\end{lemma}
\begin{proof}
Contract the triangles to get $G_0$. Let $n=|V(G_0)|$ and $d=d(G_0)=d(G)$. Take the partition $L,R$ and the red
colour $i$ from Lemma~\ref{lem:partition} for $G_0$. Keep only the
edges between $L$ and $R$. For each colour missing at a vertex
of $R$, attach a new left leaf there in that colour. Deleting
edges and adding leaves preserve~\eqref{eq:noalt}.

Each colour now covers $R$. Thus the new part difference $q$
equals the number of left vertices missing red. In $G_0$ let
$a$ count vertices missing red in $L$, let $b$ count missing
nonred colours in $R$ with multiplicity, and let $x$ count red
edges inside $L$.

Among the original left vertices, exactly $a+2x$ now miss red.
A new leaf misses red exactly when its edge is nonred. There
are $b$ such leaves, since no nonred edge was lost at $R$.
As $a+b\le d$, we obtain
\[
     q=a+2x+b\le d+2x\le 3s+2(2s-3)_+=Q(s).
\]
Now add $Q(s)-q$ isolated vertices on the left. Exactly $Q(s)$
left vertices miss red, of which $a+2x\le d_i+2x$ were in $G_0$.
As $Q(s)\ge d+2x$, we have added at least $d-d_i\ge2d/3$ vertices
in all. Hence $A(Q(s))\ge n+2d/3$. By Section~\ref{sec:contract},
$|V(G)|\le2n+d-2\le2A(Q(s))$.
\end{proof}

The following comparison will be used to determine the growth exponent.
\begin{corollary}\label{cor:comparison}
Every minimal support $H$ for $t$ sets of at most $s$ vertices satisfies
\begin{equation}\label{eq:comparison}
 c(H)\le \binom t3 A(Q(s))
       \le \binom t3 Q(s)^3,
 \qquad Q(s)=\max\{3s,7s-6\}.
\end{equation}
\end{corollary}
\begin{proof}
By~\eqref{eq:reduction}, twice the cyclomatic number is at most
the sum of the orders of the graphs $C_I$. Lemma~\ref{lem:toA}
bounds each such order by $2A(Q(s))$, including the empty case.
Summing over the $\binom t3$ triples gives the first inequality.
The second follows from Lemma~\ref{lem:A}.
\end{proof}

\section{Quantitative bounds and finite bases}\label{sec:count}

\subsection{Common vertices of three paths}

\noindent We now prove Theorem~\ref{thm:sets}. In a bipartite graph
three two-colour paths have at most one common vertex. In a general
graph they may even share a triangle. We count each triangle once
and then add back its two other vertices.

Let $G$ be a nonempty properly three-edge-coloured graph satisfying
\eqref{eq:noalt}. Let $d=d(G)$. For each $i$, choose a path $P_i$
of the two colours other than $i$. On each path count a triangle as one
entry and each vertex outside the triangles as one entry.
Triangles are disjoint and occupy three consecutive positions
on each of their paths. Skipping the two internal path edges
preserves the alternation.

For a triple $P_1,P_2,P_3$, let $m$ be the number of common
entries and $r$ the number of triangles among them. Each entry
occurs in exactly one triple. Thus
\begin{equation}\label{eq:entries}
                \tfrac12 |V(G)|=\sum_{P_1,P_2,P_3}(m/2+r).
\end{equation}
We will bound $m$ by four and $r$ by one, each with an error term.
This gives $4/2+1=3$. We bound the excess by counting bridges.

Choose the three forests of Section~\ref{sec:forests} once, using
$G$ before contraction. Call an entry outside the triangles a
\emph{single vertex}.

\subsubsection{Bridges that separate two entries}

\noindent Fix $\{i,j,k\}=\{1,2,3\}$ and call $i$ red. In the forest
$\mathcal T_i$ of Section~\ref{sec:forests}, mark a node $e$ if it
has exactly two children, both links are double and neither child
is a leaf. We also call the red edge $e$ marked. Each end of $e$
then has two nonred neighbours in $W_e$. Thus $e$ belongs to $G$ and is
not an edge of any triangle. Indeed, the opposite corner of
such a triangle would be outside $W_e$, as $e$ is a bridge there.

Extend $P_j,P_k$ by any new red edges incident with their ends.
Each path meets $W_e$ in an interval or misses it. This holds at
the roots. Within $W_e$ a path can use at most one edge to any
child component, since the link meets one end of $e$ and the path
uses just one nonred colour. The assertion follows by induction.

In the forest, represent a single vertex by its incident red edge
and a triangle by its internal red edge. On either path, locate
the vertex at the vertex itself and the triangle at its internal
red edge. An entry is represented in the subtree at $e$ exactly
when this position lies in $W_e$, even if the third corner of a
triangle lies outside $W_e$. Thus the entries represented in
a subtree occur consecutively on each path.

\begin{lemma}\label{lem:separate}
Let $X,Y$ be distinct entries common to $P_j,P_k$. At each of
$X,Y$ that is a single vertex, suppose exactly one of the two paths
towards the other entry starts with red. Their representatives
lie below different children of their lowest common ancestor $e$.
Both paths from $X$ to $Y$ cross $e$ in the same direction.
There are exactly two children and both links are double.
If the child on the side of $X$ is a leaf, then $X$ is a triangle
and both paths leave it by $e$.
\end{lemma}
\begin{proof}
Both representatives lie in the same tree. Only two single
vertices could share a representative, and then both paths
would join them by that red edge, contrary to the hypothesis.

Suppose the representative $f$ of $X$ is an ancestor of that of
$Y$. Both paths between their positions stay in $W_f$.
If $X$ is a single vertex, either both start with $f$ or neither
does, according as $f$ separates their positions or not. Both cases are excluded.

If $X$ is a triangle, the corner opposite $f$ lies outside $W_f$.
Each path joins that corner to a different end of $f$. Since
neither can visit the corner between $f$ and $Y$, they leave
$X$ towards $Y$ at opposite ends of $f$.
These two subpaths meet at the position of $Y$, giving a route
around the bridge $f$ in $W_f$. This too is impossible. Interchanging
$X,Y$ proves that neither representative is an ancestor of the other.

At their lowest common ancestor $e$, both paths stay in $W_e$
between the two child components. On either path the two links
are crossed in the same nonred colour, so they meet opposite
ends of $e$. Thus both paths cross $e$ in the same direction.
Together they use both nonred colours at each end. This accounts
for all children and both links are double.

If the child on the side of $X$ is a leaf, its red edge and
the double link form a triangle. As triangles are disjoint,
this triangle is $X$. Both paths leave it by $e$.
\end{proof}

\subsubsection{Two counts on the same three paths}

\noindent Fix $P_1,P_2,P_3$. Let $f_i$ count the marked edges of
colour $i$ on $P_j,P_k$ with a common entry represented in each
child subtree. Let $f=f_1+f_2+f_3$.

\begin{claim}\label{cl:entries}
The number $m$ of common entries and the number $r$ of common triangles satisfy
\begin{equation}\label{eq:four}
                 m\le 4+4f,\qquad r\le 1+2f .
\end{equation}
\end{claim}
\begin{proof}
Let $U$ be a set of common entries, ordered on each path by
ignoring all other entries. Suppose a marked edge separates two
members as in Lemma~\ref{lem:separate} and represents none in $U$.
On both paths through the edge, its child subtrees give two blocks
on opposite sides. Their union is an interval since it consists
of all members represented in the subtree rooted at the edge.

We use the edge when each block contains a first or last member
of $U$ on one of these two paths. If these extremes are on the
same path, the blocks exhaust $U$. Otherwise the union reaches
an end on each path, so any remaining members form a third block
on both paths (Figure~\ref{fig:five}).

Repeat within each block. An edge used once cannot split a
descendant block, which misses at least one child subtree.
Nor can it split two groups in different branches. Their first
separating split puts them in disjoint intervals on two paths.
At least one of these contains the proposed edge, which cannot
lie between members of both groups on that path.
Thus if $b$ edges are available and we can split down to singletons,
the starting group has at most $1+2b$ members.

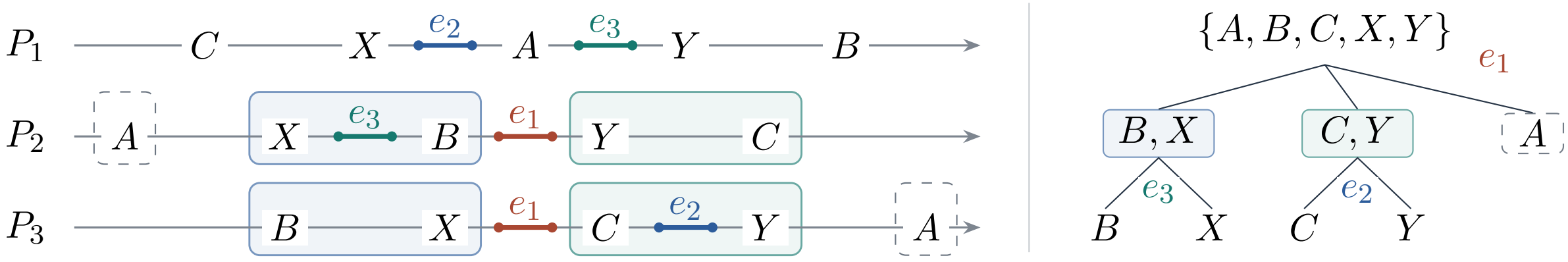
\begin{figure}[ht]
\centering
\begin{adjustbox}{max width=\linewidth}
\begin{tikzpicture}[x=1cm,y=1cm,font=\small,
  pair/.style={rounded corners=3pt,draw=#1!64,fill=#1!7,line width=.55pt},
  entry/.style={fill=white,inner sep=1.3pt,minimum width=4.6mm},
  box/.style={rounded corners=2pt,draw=#1!64,fill=#1!7,inner sep=2pt,minimum width=1.12cm}]
\foreach \x/\y/\col in {1.62/.92/blue,4.86/.92/teal,1.62/0/blue,4.86/0/teal}
 \draw[pair=\col] (\x-.36,\y-.28) rectangle (\x+1.98,\y+.45);
\foreach \x/\y in {0/.92,8.10/0}
 \draw[rounded corners=3pt,dashed,draw=ink!68] (\x-.31,\y-.28) rectangle (\x+.31,\y+.45);
\foreach \p/\x/\y/\row in {1/.81/1.84/{C,X,A,Y,B},2/0/.92/{A,X,B,Y,C},3/1.62/0/{B,X,C,Y,A}}{
 \node[left] at (-.65,\y) {$P_{\p}$};
 \draw[ink!60,line width=.6pt,-{Stealth[length=5pt]}] (-.51,\y)--(8.65,\y);
 \foreach \v [count=\z from 0] in \row {
   \node[entry] at (\x+\z*1.62,\y) {$\v$};
 }}
\foreach \x/\y/\c/\col in {3.24/1.84/2/blue,4.86/1.84/3/teal,
  2.43/.92/3/teal,4.05/.92/1/rust,4.05/0/1/rust,5.67/0/2/blue}{
 \draw[line width=1.35pt,\col] (\x-.27,\y)--(\x+.27,\y) node[midway,above,inner sep=1.6pt] {$e_{\c}$};
 \foreach \z in {-.27,.27}\fill[\col] (\x+\z,\y) circle(1.45pt);
}
\draw[ink!25] (9.14,-.25)--(9.14,2.27);
\node at (12.13,1.98) (s) {$\{A,B,C,X,Y\}$};
\node[box=blue] at (10.45,.95) (bx) {$B,X$};
\node[box=teal] at (12.46,.95) (cy) {$C,Y$};
\node[box=ink,dashed,fill=white,minimum width=.62cm] at (14.23,.95) (a) {$A$};
\draw[ink] (bx.north)--(s.south)--(a.north) (s.south)--(cy.north);
\node[text=rust,inner sep=1pt,fill=white] at (13.85,1.68) {$e_1$};
\foreach \x/\at/\l/\r/\lab/\col in {10.45/bx/B/X/3/teal,12.46/cy/C/Y/2/blue}{
 \draw[ink] (\x-.54,.19)--(\at.south)--(\x+.54,.19);
 \node at (\x-.54,0) {$\l$};\node at (\x+.54,0) {$\r$};
 \node[inner sep=1pt,fill=white,text=\col] at (\x,.36) {$e_\lab$};
}
\end{tikzpicture}
\end{adjustbox}
\caption{The five common entries in path order (left) and the successive
splits (right). The first split uses $e_1$ on $P_2,P_3$. The two pairs
are then separated by $e_3$ on $P_1,P_2$ and $e_2$ on $P_1,P_3$.}
\label{fig:five}
\end{figure}

If a path has only one entry, both bounds hold. Otherwise direct
all three paths in one of four ways up to simultaneous reversal.
At an entry let the \emph{forward colour} be the colour of the edge
leaving it, continuing the alternation at the last entry. The other
colour is the \emph{backward colour}. Reversing a path interchanges them.

Each common entry has distinct forward colours for exactly one choice.
Indeed the only possible triples of distinct colours are $(2,3,1)$ and
$(3,1,2)$, related by simultaneous reversal. The backward colours are
then distinct too. This gives four classes of entries.

Fix a class and its directions. Of the $f_i$ edges, allow those traversed in the
same direction on $P_j,P_k$. Let $b$ be the total number allowed over all colours. Suppose two
members $X,Y$ occur in that order on both paths. Since $P_i$ omits
colour $i$, exactly one of $P_j,P_k$ leaves $X$ in colour $i$ and
exactly one enters $Y$ in that colour. Lemma~\ref{lem:separate}
applies. A leaf child would give two equal forward colours at $X$
or backward colours at $Y$. Thus the edge is marked and allowed.
No marked edge represents a triangle. This edge cannot represent a
single vertex in the class either, as two forward colours agree at
its tail and two backward colours at its head.

In any group of at least two members of this class, choose
distinct entries, one first on one path and the other last on
another. Otherwise all six extremes coincide. The pair occurs
in the same order on both paths, so an allowed edge splits the
group. Each mark counted by $f$ is allowed in exactly two classes.
Reversing just one of its paths pairs the agreeing choices with
the disagreeing ones. Summing $1+2b$ gives $m\le4+4f$.

For $r$, take the first and last members $X,Y$ of a group of
at least two triangles on $P_1$. Lemma~\ref{lem:separate} applies to them
in every colour, with no condition on the directions of the paths.
For either colour 2 or 3 a mark splits the group, since $X,Y$
are extreme on $P_1$. Otherwise a child is a leaf. Its triangle
is extreme on both paths through the ancestor edge. Indeed, the
ancestor subtree contains the group by the interval property on
$P_1$, and only the leaf triangle lies on its side of the edge.

If neither colour gives a mark, the leaf triangles differ, since
the exit towards the other triangle on $P_1$ cannot have both
colours. Say $X$ is the leaf triangle for colour 2 and $Y$ for
colour 3. Then $X$ is extreme on $P_3$ and $Y$ on $P_2$. Neither
can be a leaf triangle for colour 1, since the exit at $X$ on
$P_3$ has colour 2 and that at $Y$ on $P_2$ has colour 3.
The resulting mark therefore splits the group on $P_2,P_3$.
This proves $r\le1+2f$.
\end{proof}

\subsubsection{How often can a bridge be used?}

\noindent Fix $i$. Let $s_v$ count single links in the subtree of $\mathcal T_i$ rooted at $v$.

\begin{claim}\label{cl:bridge}
Let $e$ be a marked edge of colour $i$ with children $a,b$.
Then $s_a,s_b\ge1$, and $e$ contributes to $f_i$ for at most
$1+\min(s_a,s_b)$ triples of paths.
\end{claim}
\begin{proof}
The edge $e$ fixes $P_j$ and $P_k$. If $e$ contributes to $f_i$,
then $P_i$ meets both $W_a$ and $W_b$. Each contains the position
of a common entry, and for a triangle $P_i$ visits both ends of
its internal red edge.

Add to $W_a$ the two edges of the link from $e$ and their common
end on $e$. Delete all red edges. Only subpaths of $jk$-paths
and isolated vertices remain. If $W_a$ has $n$ red edges, this
forest has $2n+1$ vertices and $2(n-1)-s_a+2$ edges from the
$n-1$ internal links and the added link. Each component meeting
$G$ lies on one $jk$-path. Thus $P_i$ has at most $s_a+1$ choices,
and similarly at most $s_b+1$.

If $s_a=0$, choose a deepest nonleaf $v$ below or equal to $a$.
Every child is a leaf with a double link and forms a triangle
with one end of $v$. Contract these triangles in $\widehat G_i$.
Only the two ends of $v$ remain in $W_v$. The incoming link is
double by $s_a=0$ if $v\ne a$ and since $e$ is marked if $v=a$.
Its edges start at the same parent vertex, giving parallel edges
or a new triangle through a contracted vertex. Section~\ref{sec:contract}
excludes both, as adding leaves preserves~\eqref{eq:noalt}.
Hence $s_a,s_b\ge1$ by symmetry.
\end{proof}

There are at most $(S_i-1)_+$ marks. Indeed, keep the nodes
whose subtrees contain a single link. By Claim~\ref{cl:bridge}, each mark retains both
children. Each leaf of the remaining forest has a single link
to an original child, so there are at most $S_i$ leaves.
A nonempty rooted forest has fewer branching nodes than leaves.

For every mark, count the single links in the child subtree with
the smaller count, breaking ties arbitrarily. Each time a fixed
link is counted on the way to the root, the number of single
links at least doubles from the chosen child to its parent.
Thus for $S_i>0$ each link is counted at most $\log_2 S_i$ times.
Together with Claim~\ref{cl:bridge} this gives
\begin{equation}\label{eq:forestsum}
 \sum_{P_1,P_2,P_3} f_i\le S_i(1+\log_2 S_i)
 \qquad(S_i>0).
\end{equation}
For $S_i=0$ the sum is zero.

Summing over the three colours and using~\eqref{eq:entries}
and Claim~\ref{cl:entries}, we obtain
\[
 |V(G)|/2\le 3p_1p_2p_3+4\sum_{P_1,P_2,P_3} f .
\]
By~\eqref{eq:links}, $S_i\le p_j+p_k-2$. Thus if each $p_i\le s$,
we have $S_i\le2s-2$. By~\eqref{eq:forestsum},
\[
 |V(G)|/2\le 3s^3+24(s-1)\log_2(4s).
\]
For Section~\ref{sec:mimic} we keep the product $p_1p_2p_3$.
Using $S_i\le d$ and $\sum_i S_i\le2d$ in~\eqref{eq:forestsum} gives
\begin{equation}\label{eq:dcount}
 |V(G)|/2\le 3p_1p_2p_3+8d\log_2(2d).
\end{equation}

\begin{proof}[Proof of Theorem~\ref{thm:sets}]
Each nonempty $C_I$ in~\eqref{eq:reduction} has at most $s$ paths
in each family. Thus $|V(C_I)|\le6s^3+48(s-1)\log_2(4s)$.
Summing proves the theorem. The bipartite bound follows from
Lemma~\ref{lem:bip}.
\end{proof}

\subsection{Finite bases and their orders}\label{sec:basis}

We now pass from the bound on branching to a finite basis. A
\emph{bisubdivision} of a graph is obtained by subdividing every edge
an even number of times, possibly zero. Thus each edge is replaced
by an odd-length path, and the interiors of these paths are disjoint
and avoid the original vertices.

The relation $H\preceq_X G$ has the following equivalent description
\cite{L78}: $G$ contains a bisubdivision $B$ of $H$ in which each
vertex of $X$ represents itself, and $G-V(B)$ has a perfect matching.
To prove the forward implication, start with $B=H$ and an empty
matching outside it, and follow the operations defining $\preceq_X$.
Adding an edge leaves both objects unchanged, and adding a $K_2$
component adds its edge to the matching. If an edge $ab$ is
subdivided into $auvb$, subdivide it in $B$ when it belongs to $B$.
Otherwise, replace $ab$ by $au,vb$ when $ab$ belongs to the outside
matching, and add $uv$ to that matching when it does not. These
updates preserve a bisubdivision and a perfect matching of its
complement. Conversely, given $B$ and such a matching, first obtain
$B$ from $H$ by subdivisions, add the matching edges as $K_2$
components, and then add the remaining edges of $G$.

\begin{lemma}\label{lem:basis}
For fixed $X$ and $\mathcal X$, the class $\mathcal K(X;\mathcal X)$
has a finite basis if and only if $n_{\ge3}(G)$ is bounded over its
minimal supports. Moreover, every basis graph $H$ satisfies
\begin{equation}\label{eq:basis}
 |V(H)|\le 2|X|-\rho+2n_{\ge3}(H),
 \qquad \rho=\max_i|X_i|.
\end{equation}
\end{lemma}

\begin{proof}
Suppose first that the basis is finite, and let $G\in\mathcal K$
be a minimal support. Choose a basis graph $H$ with $H\preceq_X G$.
Such a graph exists because every nonempty sequence of the defining
operations increases the number of edges. By the equivalent
description above, $G$ contains a bisubdivision $B$ of $H$ fixing
$X$, and $G-V(B)$ has a perfect matching $M$. The spanning subgraph
with edge set $E(B)\cup M$ belongs to $\mathcal K$, since it is
obtained from $H$ by subdivisions and addition of $K_2$ components.
Minimality gives $E(G)=E(B)\cup M$, and consequently
$n_{\ge3}(G)=n_{\ge3}(H)$. Finiteness of the basis therefore gives
the required bound.

Conversely, let $H$ be a basis graph. It is a minimal support,
and every $K_2$ component meets $X$. Put
\[
 W=X\cup\{v\in V(H):\deg_H(v)\ge3\},
 \qquad U=V(H)\setminus W.
\]
No vertex of $U$ is isolated, since it must be covered after every
prescribed deletion. If $u\in U$ has only one neighbour $v$, the
edge $uv$ belongs to every perfect matching of every $H-X_i$.
Thus no other edge at $v$ can be forced, so minimality makes $uv$
a component. Its other end $v$ belongs to $X$.

We claim that $U$ is independent. Otherwise two adjacent vertices
$u,v\in U$ both have degree two. Let $a,b$ be their respective
other neighbours. Some index forces $au$. In the corresponding
perfect matching, $v$ must be matched to $b$, so $a\ne b$.
Furthermore, $ab\notin E(H)$. Indeed, any perfect matching of
any $H-X_i$ using $ab$ would also use $uv$, and replacing these
two edges by $au,vb$ shows that no index could force $ab$.
Now delete $u,v$ and add $ab$. For every prescribed deletion,
a perfect matching is obtained by omitting $uv$ if it is used,
or replacing $au,vb$ by $ab$ otherwise. The resulting graph
belongs to $\mathcal K$, and subdividing $ab$ twice recovers $H$.
This contradicts the definition of a basis graph.

Choose $i$ with $|X_i|=\rho$. Since $U$ is independent and
$X_i\subseteq W$, a perfect matching of $H-X_i$ matches $U$
into $W\setminus X_i$. Hence
\[
 |U|\le |W|-\rho,\qquad
 |V(H)|\le2|W|-\rho
          \le2|X|-\rho+2n_{\ge3}(H).
\]
This proves~\eqref{eq:basis}. A bound on the number of branching
vertices of minimal supports therefore bounds the orders of all
basis graphs. There are only finitely many simple graphs of
bounded order up to isomorphisms fixing $X$ pointwise.
\end{proof}

\begin{proof}[Proof of Theorem~\ref{thm:basis}]
By Theorem~\ref{thm:sets},
\[
 n_{\ge3}(H)\le b(H)
 \le\binom t3\bigl(6s^3+48(s-1)\log_2(4s)\bigr)
\]
for every minimal support. Lemma~\ref{lem:basis} proves that
the basis is finite and gives
\[
 |V(H)|\le2|X|-\rho+
 \binom t3\bigl(12s^3+96(s-1)\log_2(4s)\bigr)
\]
for every basis graph, as asserted.
\end{proof}

For bipartite graphs, restrict edge addition to pairs in distinct
parts. The ends $a,b$ of the path $auvb$ in the proof above are
then in distinct parts, so the same argument applies to the
bipartite basis.

\subsection{Singletons and small symmetric differences}\label{sec:singletons}

For singleton deletion sets the three-colour graph has a particularly
simple form. This gives the sharp bound on $b(H)$ and determines
the largest basis graph for three singletons.

\begin{lemma}\label{lem:onepath}
Let $F$ have a proper three-edge-colouring satisfying
\eqref{eq:noalt}. If $p_{23}(F)=d_1(F)=1$, then $F$ is a single
vertex or a triangle.
\end{lemma}

\begin{proof}
By Section~\ref{sec:contract}, the triangles of $F$ are disjoint,
and contracting all of them preserves the absence of alternating
cycles and each missing-colour count $d_i$, without creating a
new triangle. In view of~\eqref{eq:paths}, the number $p_{23}$
is preserved as well. It suffices to show that the contracted
graph has only one vertex: at most one of the original disjoint
triangles can then have been contracted.

We may therefore assume that $F$ is triangle-free. Its edges of
colours 2 and 3 form a spanning path $v_1\ldots v_n$. The ends of
each edge of colour 1 have subscripts of the same parity.
Otherwise that edge and the intervening path form a 2- or
3-alternating cycle. Furthermore, if $a<b<c<d$ and $v_av_c,v_bv_d$
have colour 1, then $a$ and $b$ have the same parity. If not,
the two segments $v_a\ldots v_b$ and $v_c\ldots v_d$ begin and
end in the same colour, and together with the two colour-1 edges
give an alternating cycle.

Suppose that colour 1 occurs, and choose an edge $v_av_c$ of
that colour with $a<c$ and $c-a$ minimum. Every vertex $v_b$
with $a<b<c$ and $b-a$ odd is missed by colour 1. Indeed, a
colour-1 edge from $v_b$ to another vertex between $v_a$ and
$v_c$ contradicts the minimality of $c-a$, and one to a vertex
outside this interval contradicts the preceding crossing-edge
observation. There are $(c-a)/2$ such vertices. Thus
$(c-a)/2\le d_1(F)=1$, so $c-a=2$, giving a triangle. This
contradiction shows that colour 1 is absent, and then
$n=d_1(F)=1$.
\end{proof}

For a family of prescribed sets write
\[
 \delta_{ij}=\tfrac12|X_i\triangle X_j|\qquad(1\le i<j\le t).
\]
Whenever a support exists, all $X_i$ have the same cardinality
modulo two. Hence each $\delta_{ij}$ is an integer, and
$\delta_{ij}\le s$ when $|X_i|\le s$.

\begin{proposition}\label{prop:diff}
Let $H$ be a minimal support for $X_1,\ldots,X_t$. If $H$ is
bipartite, then
\begin{equation}\label{eq:diffbip}
 b(H)\le\sum_{1\le i<j<k\le t}
              \delta_{ij}\delta_{ik}\delta_{jk}.
\end{equation}
If $\delta_{ij}\le1$ for every $i<j$, then for arbitrary $H$,
\begin{equation}\label{eq:diffgeneral}
 b(H)\le3\sum_{1\le i<j<k\le t}
              \delta_{ij}\delta_{ik}\delta_{jk}.
\end{equation}
\end{proposition}

\begin{proof}
For each triple $I$, take a minimal support $H_I$ in $H$ for
the three indexed sets, and let $C_I$ be its graph from
Lemma~\ref{lem:core}. Lemma~\ref{lem:triples} gives
\[
 b(H)\le\sum_{|I|=3}|V(C_I)|.
\]
For $I=\{i,j,k\}$, the three two-colour path counts of $C_I$
are at most $\delta_{ij},\delta_{ik},\delta_{jk}$, after identifying
the three colours with the indices in $I$. If $H$ is bipartite,
so is each $C_I$, and Lemma~\ref{lem:bip} gives
$|V(C_I)|\le\delta_{ij}\delta_{ik}\delta_{jk}$. Summing proves
\eqref{eq:diffbip}.

Now assume that every $\delta_{ij}\le1$. If any one of the three
values for $I$ is zero, the corresponding path count of $C_I$
is zero, so $C_I$ is empty. Otherwise all three values are one.
If $C_I$ is nonempty, each of its three path counts is a positive
integer and hence equals one. Equation~\eqref{eq:paths} gives
$d_1(C_I)=d_2(C_I)=d_3(C_I)=1$. Lemma~\ref{lem:onepath} therefore
implies $|V(C_I)|\le3$. Summing proves~\eqref{eq:diffgeneral}.
\end{proof}

The bipartite estimate refines the bound of Lov\'asz~\cite{L78}
by retaining the symmetric differences. Equality can occur.
For example, let $H$ be a star with leaves
$x_1,\ldots,x_t$, and put
$X_i=\{x_1,\ldots,x_t\}\setminus\{x_i\}$. Each $H-X_i$ is a single
edge. All $\delta_{ij}$ are one, and both sides
of~\eqref{eq:diffbip} equal $\binom t3$.

The bipartite version of Lemma~\ref{lem:basis}, together
with~\eqref{eq:diffbip}, also gives the refined basis bound
\[
 |V(H)|\le2|X|-\rho+
        2\sum_{1\le i<j<k\le t}\delta_{ij}\delta_{ik}\delta_{jk}
\]
for every bipartite basis graph $H$.

\begin{corollary}\label{cor:singleton}
If $|X_i|\le1$ for all $i$, then every minimal support $H$
satisfies $b(H)\le3\binom t3$. The constant $3$ is best possible.
\end{corollary}

\begin{figure}[htbp]
\centering
\begin{adjustbox}{max width=\linewidth}
\begin{tikzpicture}[x=0.82cm,y=0.82cm,font=\small,
  ordinary/.style={circle,fill=black,inner sep=1.8pt},
  terminal/.style={circle,draw=black,fill=white,inner sep=2.1pt}]
\coordinate (v1) at (0,1.0);
\coordinate (v2) at (-1,-.65);
\coordinate (v3) at (1,-.65);
\coordinate (u1) at (0,1.85);
\coordinate (x1) at (0,2.7);
\coordinate (u2) at (-1.8,-1.08);
\coordinate (x2) at (-2.6,-1.51);
\coordinate (u3) at (1.8,-1.08);
\coordinate (x3) at (2.6,-1.51);
\draw[line width=.65pt] (v1)--(v2)--(v3)--cycle;
\foreach \i in {1,2,3}
  \draw[line width=.65pt] (v\i)--(u\i)--(x\i);
\foreach \i in {1,2,3}{
  \node[ordinary] at (v\i) {};
  \node[ordinary] at (u\i) {};
  \node[terminal] at (x\i) {};
}
\node[left=4pt] at (v1) {$v_1$};
\node[below=4pt] at (v2) {$v_2$};
\node[below=4pt] at (v3) {$v_3$};
\node[left=4pt] at (u1) {$u_1$};
\node[above left=2pt] at (u2) {$u_2$};
\node[above right=2pt] at (u3) {$u_3$};
\node[above=4pt] at (x1) {$x_1$};
\node[below left=2pt] at (x2) {$x_2$};
\node[below right=2pt] at (x3) {$x_3$};
\end{tikzpicture}
\end{adjustbox}
\caption{The sharp singleton example. Deleting $x_i$ forces the
perfect matching $M_i$ displayed in the proof. The same graph is
the unique nine-vertex basis graph for the three labelled terminals.}
\label{fig:example}
\end{figure}
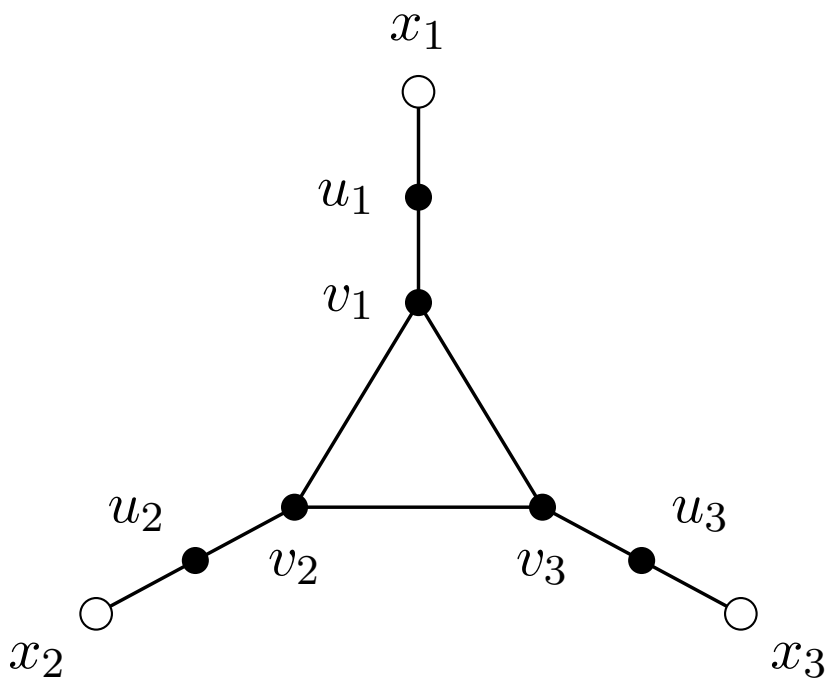

\begin{proof}
The upper bound follows from Proposition~\ref{prop:diff}, since
$\delta_{ij}\le1$. For sharpness, start with a triangle
$v_1v_2v_3v_1$ and attach the three disjoint paths $v_i u_i x_i$,
$1\le i\le3$. Put $X_i=\{x_i\}$, and call the resulting graph
$F$; see Figure~\ref{fig:example}. For $\{i,j,k\}=\{1,2,3\}$,
the vertices $u_i,x_j,x_k$ have degree one in $F-x_i$, so its
unique perfect matching is
\[
 M_i=\{v_i u_i,\ u_jx_j,\ u_kx_k,\ v_jv_k\}.
\]
Since $E(F)=M_1\cup M_2\cup M_3$, every edge is forced and
$F$ is a minimal support. Its only vertices of degree at least
three are $v_1,v_2,v_3$, all of degree three. Thus
$b(F)=n_{\ge3}(F)=3$, proving sharpness. The same example
disproves Conjecture~\ref{conj:LP}.
\end{proof}

We next bound the number of degree-two vertices outside $X$ for
three deletion sets. This also gives the bound on the order of a
basis graph used in Section~\ref{sec:exact}.

\begin{lemma}\label{lem:three-leaves}
Let $H$ be a basis graph for three sets with $X=X_1\cup X_2\cup X_3$.
Let $D$ be the set of cubic vertices and $U=V(H)\setminus(X\cup D)$.
Then $\Delta(H)\le3$, $D\cap X=\varnothing$, and the vertices in $U$
have degree two and are adjacent to distinct leaves in $X$. In particular,
\[
 |V(H)|\le n_{\ge3}(H)+2|X|.
\]
\end{lemma}
\begin{proof}
Choose a perfect matching $M_i$ of $H-X_i$ for each $i$. Their union
is $H$. Thus $\Delta(H)\le3$ and each vertex in $X$ has degree at
most two. By the proof of Lemma~\ref{lem:basis}, $U$ is independent
and a leaf in $U$ would have its neighbour in $X$. Deleting that
neighbour would isolate the leaf. Since each $M_i$ covers $U$,
all vertices of $U$ have degree two.

At each $u\in U$ one incident edge belongs to two matchings.
Its other end has degree at most two, so it lies in $X$ by
independence. It is therefore covered by just those two matchings
and must be a leaf. Different vertices of $U$ give different leaves.
Thus $|U|\le|X|$.
\end{proof}

\begin{corollary}\label{cor:nine}
Let $X=\{x_1,x_2,x_3\}$ consist of three distinct vertices, and let
$\mathcal X=(\{x_1\},\{x_2\},\{x_3\})$. Every basis graph of
$\mathcal K(X;\mathcal X)$ has at most nine vertices. Up to
isomorphism fixing $X$ pointwise, the graph in
Figure~\ref{fig:example} is the unique basis graph of order nine.
\end{corollary}

\begin{proof}
Let $H$ be a basis graph and use $D,U$ from
Lemma~\ref{lem:three-leaves}. By Corollary~\ref{cor:singleton},
$|D|\le3$. Hence $|V(H)|=|X|+|D|+|U|\le3+3+3=9$.

If equality holds, all three vertices of $X$ are leaves with
distinct neighbours in $U$. Each vertex of $U$ has its other
neighbour in $D$. Exactly three edges therefore join $U$ to $D$,
and $2|E(H[D])|=3|D|-3=6$. Since $H$ is simple, $H[D]$ is a
triangle, each of whose vertices has exactly one neighbour in $U$.
This is the graph in Figure~\ref{fig:example}, up to an isomorphism
fixing $X$ pointwise.

Conversely, the graph in Figure~\ref{fig:example} is a minimal
support by the proof of Corollary~\ref{cor:singleton}. Its only
vertices of degree two are $u_1,u_2,u_3$, which are pairwise
nonadjacent, and it has no $K_2$ component. Thus edge addition
cannot be the last operation producing it from a smaller member
of $\mathcal K$, by edge minimality; a subdivision by two new
vertices cannot be the last operation, because the new vertices
would be adjacent and of degree two; and addition of a $K_2$
component cannot be the last operation. It is therefore a basis
graph.
\end{proof}

\section{Three extremal problems and their common exponent}\label{sec:exact}

\noindent We first express $h(s,3)$ in terms of the order of a
three-edge-coloured graph. Attaching paths to this graph gives
the other two extrema in Theorem~\ref{thm:extrema}. We then pass
from three sets to any fixed $t\ge3$ and prove
Theorem~\ref{thm:growth}.

\subsection{The cyclomatic number for three sets}

\noindent Let $N(s)$ be the maximum order of a properly
three-edge-coloured graph satisfying \eqref{eq:noalt} with
$d_1=d_2=d_3=s$. Let $N_{\rm bip}(s)$ be the same maximum
over bipartite graphs. Both maxima are finite by
Lemmas~\ref{lem:A} and~\ref{lem:toA}. The graph on $s$ isolated vertices is allowed.

\begin{theorem}\label{thm:exact}
For every positive integer $s$,
\[
 h(s,3)=1+\frac{N(s)-3s}{2},\qquad
 h_{\rm bip}(s,3)=1+\frac{N_{\rm bip}(s)-3s}{2}.
\]
Moreover, $h(s,3)\ge 2h_{\rm bip}(s,3)+\lceil 3s/2\rceil-1$.
\end{theorem}

\begin{proof}
In each component at least two colours are missing somewhere.
Otherwise two colours would form alternating cycles. If there
are two components, choose a vertex in each so that they miss
distinct colours $i,j$, respectively. In the bipartite case put
both vertices on the left by interchanging parts if necessary.

Join them to a new vertex by edges of colours $i,j$ and attach
a leaf to it in the third colour. All three new edges are bridges,
so~\eqref{eq:noalt} and the cyclomatic number are preserved. We add
two vertices and one edge of each colour, leaving every $d_i$
unchanged. Thus any graph attaining either maximum is connected.

In a connected graph $G$ of order $n$ with $d_1=d_2=d_3=s$,
the degree sum gives $c(G)=1+(n-3s)/2$. In a graph attaining either
maximum, take $X_i$ to be the vertices missing colour $i$.
The only perfect matching after deleting $X_i$ is the colour
class $i$. Thus every support contains every edge. This proves
the lower bounds.

Conversely, let $H$ be a minimal support for three sets of size
at most $s$. Take $C$ from Lemma~\ref{lem:core}. If $C$ is empty,
start with one isolated vertex instead. In either case the
cyclomatic number is $c(H)$ and $p_1,p_2,p_3\le s$.

We equalize the path counts, since an individual $d_i$ may exceed $s$. While some $p_i<s$, choose a smallest $p_i$.
Then $d_i=p_j+p_k-p_i\ge p_i\ge1$. Attach a leaf in colour $i$
at a vertex missing $i$. This extends an $ij$-path and an
$ik$-path but creates one isolated vertex in colours $j,k$.
Thus only $p_i$ increases, by one. When all three counts reach
$s$, \eqref{eq:paths} gives $d_1=d_2=d_3=s$.

No step creates a cycle or destroys bipartiteness when present.
Join the components as above. The resulting graph has order
$2c(H)+3s-2$, proving the reverse inequalities.

For the remaining inequality let $G$ be any bipartite graph counted by $N_{\rm bip}(s)$, with
parts $L,R$ and order $n$. Replace each $v\in L$ by a triangle
$v_1v_2v_3$, attaching its edge of colour $i$ at $v_i$ if present.
Give the edge opposite $v_i$ colour $i$. The colouring is proper
and each $d_i$ is unchanged.

Fix a colour $i$. Deleting the vertices missing $i$ removes
$v_i$ precisely when $v$ missed $i$ in $G$. Thus the intact
triangles and surviving right vertices are equally numerous,
one of each per old edge of colour $i$. In a perfect matching
each intact triangle needs a right vertex, so it uses exactly one.
Every remaining pair in a damaged triangle must match internally.
The external edges therefore induce a perfect matching on the
ends of the old colour class $i$. This matching is unique and
forces the internal edges. Hence~\eqref{eq:noalt} still holds.

This proves $N(s)\ge n+2|L|$. Taking $n=N_{\rm bip}(s)$ with
$|L|\ge |R|$ gives $N(s)\ge2N_{\rm bip}(s)$. The two equalities
and integrality give the stated inequality.
\end{proof}

The proof only adds vertices to $C$ when making the path counts equal.
Hence $|V(C_I)|\le N(s)$, and similarly in the bipartite case.
By~\eqref{eq:reduction},
\begin{equation}\label{eq:N}
 2h(s,t)\le\binom t3 N(s),\qquad
 2h_{\rm bip}(s,t)\le\binom t3 N_{\rm bip}(s).
\end{equation}

For $t\ge3$, repeat one of the first three sets as needed.
Since $N_{\rm bip}(s)\ge A(s)$,
\begin{equation}\label{eq:general-lower}
 h_{\rm bip}(s,t)\ge1+\tfrac12(A(s)-3s),\qquad
 h(s,t)\ge 1+A(s)-s .
\end{equation}
For the second inequality expand the left part of a graph
attaining $A(s)$. Since $2|L|=A(s)+s$, the same argument gives
$N(s)\ge2A(s)+s$. A graph attaining $A(s)$ is connected by the same joining
argument, since all missing colours occur on the left and the
new right vertex has degree three.

\subsection{One graph attaining all three extrema}

\begin{proof}[Proof of Theorem~\ref{thm:extrema}]
We work in either graph class and omit the subscripts.
By Theorem~\ref{thm:exact}, $N(s)=2h(s,3)+3s-2$.
It remains to prove $z(s,3)=N(s)$ and $v(s,3)=N(s)+6s$.
For a minimal support $H$ with three sets, Lemma~\ref{lem:core}
retains every cubic vertex in $C$. As noted before~\eqref{eq:N},
$|V(C)|\le N(s)$. Thus $z(s,3)\le N(s)$, and
Lemma~\ref{lem:three-leaves} gives $v(s,3)\le N(s)+6s$.

Take a graph $G$ attaining $N(s)$. It is connected by the proof
of Theorem~\ref{thm:exact}. For each colour $i$ missing at a
vertex $w$, attach a path $wu_{w,i}x_{w,i}$ with two new vertices.
Use different vertices for every occurrence, even at the same $w$.
Let $X_i$ consist of the new leaves $x_{w,i}$ of type $i$.
Let $H$ be the resulting graph and $X=X_1\cup X_2\cup X_3$.

In $H-X_i$, the paths of type $i$ force their inner edges, while
all other paths force their leaf edges. The old vertices left to
match are exactly the ends of the colour-$i$ edges. Their perfect
matching is unique by~\eqref{eq:noalt}. Each old edge occurs in
the matching of its colour, and each new edge occurs in at least
one of the three matchings. Hence $H$ is a minimal support.

Every old vertex now has degree three. The only degree-two vertices
are the pairwise nonadjacent $u_{w,i}$. Thus no subdivision by two
vertices can be undone, and there is no $K_2$ component. Together
with edge minimality this proves that $H$ is a basis graph.
It has $N(s)$ cubic vertices and $N(s)+6s$ vertices in all.
The new paths preserve bipartiteness when present and do not change
$c(G)=h(s,3)$. Any conformal subgraph satisfying the deletion
conditions extends to a support of the same cyclomatic number.
Since $H$ is minimal, the least such number is $c(H)$.
\end{proof}

For $t\ge3$, repeating a deletion set changes neither minimality
nor the basis order for a fixed $X$. Conversely, the triple count
in Lemma~\ref{lem:triples} and the estimate preceding~\eqref{eq:N}
give $n_{\ge3}(H)\le b(H)\le\binom t3 N(s)$ for any minimal support.
Using~\eqref{eq:basis} and $|X|\le st$, we obtain
\begin{equation}\label{eq:extrema}
 \begin{aligned}
 N(s)&\le z(s,t)\le\binom t3 N(s),\\
 N(s)+6s&\le v(s,t)\le 2\binom t3 N(s)+2st .
 \end{aligned}
\end{equation}
These inequalities also hold in the bipartite case with the
corresponding subscripts.

\subsection{A product construction and the exponent}

\begin{lemma}\label{lem:product}
For positive integers $a,b$ we have $A(ab)\ge A(a)A(b)$.
\end{lemma}
\begin{proof}
In a graph attaining $A(a)$ replace each vertex by a copy of a graph
attaining $A(b)$, interchanging the parts at right vertices. For
each edge $uv$ of colour $i$ with $u$ on the left, match the $b$
left vertices missing $i$ in the copy at $u$ to the $b$ right
vertices missing $i$ at $v$, in colour $i$.

Each copy uses its missing vertices at most once per colour,
since the original colouring is proper. For each colour, only the copies at the $a$ left vertices
missing it have any vertices still missing it, namely $b$ per copy
on the left. Thus the part difference is $ab$. For each $i$ order the copies as in a topological
order of the original $D_i$. All edges between copies point
forward in the new $D_i$. A directed cycle would have to stay
in one copy, which is impossible since swapping the parts simply
reverses all arcs. This gives $A(a)A(b)$ vertices as required.
\end{proof}

\begin{proof}[Proof of Theorem~\ref{thm:growth}]
By Lemma~\ref{lem:A}, $2\le\alpha\le3$. For fixed $a\ge2$ and
$s\ge a$, let $m=\lfloor\log_a s\rfloor$. By monotonicity and
Lemma~\ref{lem:product}, $A(s)\ge A(a^m)\ge A(a)^m$. Since $m/\log_a s\to1$,
$\liminf_{s\to\infty}\log_s A(s)\ge\log_a A(a)$.
Taking the supremum gives the lower limit at least $\alpha$,
and the upper limit is at most $\alpha$ by definition.

For fixed $t\ge3$ and $s\ge6$, $A(s)\ge s^2\ge6s$, so \eqref{eq:comparison} and~\eqref{eq:general-lower} give
\[
 \tfrac14 A(s)\le h_{\rm bip}(s,t)\le h(s,t)
       \le \binom t3 Q(s)^\alpha .
\]
Since $Q(s)\le7s$, taking logarithms proves the two limits for
$h$ and $h_{\rm bip}$. At $t=3$, Theorem~\ref{thm:exact}
gives $N(s)=s^{\alpha+o(1)}$ and the same estimate for
$N_{\rm bip}(s)$, since $\alpha\ge2$. The other four limits
follow from~\eqref{eq:extrema} for fixed $t$. The strict lower bound on
$\alpha$ follows from the construction in Subsection~\ref{sec:lower}.
\end{proof}

For fixed $t\ge3$, this also shows that $h(s,t)=O(s^r)$ exactly when
$\alpha\le r$, equivalently $A(a)\le a^r$ for all integers $a\ge2$.

\subsection{Two recursive constructions for the lower bound}\label{sec:lower}

\noindent To prove $\alpha\ge\log_2 5$ we join graphs of two types.
Count the vertices missing colours 1, 2 and 3 in units of $q$.
Type $A$ has counts $(1,1,1)$ on the left and $(0,0,0)$ on the
right. In type $B_1$ we change these to $(2,1,1)$ and $(1,0,0)$.
Both types are bipartite with a proper three-edge-colouring satisfying~\eqref{eq:noalt}.
In $B_i$ the exceptional colour is $i$. A bar interchanges the parts.

Let $B(q)$ be the maximum order for type $B_1$, equivalently for
any fixed $B_i$. It is finite by~\eqref{eq:paths} and Lemma~\ref{lem:bip}.
Adding a disjoint two-edge path of colours 2 and 3 with both ends
on the left shows that $B$ is nondecreasing and $B(1)\ge3$.

\begin{lemma}\label{lem:two}
For every positive integer $q$,
\begin{equation}\label{eq:two}
 A(3q)\ge 2A(q)+3B(q),\qquad
 B(2q)\ge 4A(q)+4B(q).
\end{equation}
\end{lemma}
\begin{proof}
As in Lemma~\ref{lem:product}, we join disjoint copies by matchings.
Each vertex of Figure~\ref{fig:join} represents a graph of maximum
order of the indicated type at $q$. An arrow $u\to v$ of colour
$c$ joins $q$ left vertices of copy $u$ to $q$ right vertices
of copy $v$ by a matching of colour $c$. All its ends must miss $c$.

At each copy the incoming arrows have distinct colours, as do the
outgoing arrows. At $A$ all arrows leave, and at $\overline A$ all enter.
At $B_i$ the only incoming arrow has colour $i$. The only outgoing
arrow at $\overline B_3$ has colour 3. Thus every arrow has at least
$q$ available vertices at either end. Different colours may use
the same vertex. The colouring remains proper.

For each arrow the three orders below satisfy
\begin{equation}\label{eq:order-test}
 u\text{ precedes }v\text{ in order }r\quad\Longleftrightarrow\quad r=c .
\end{equation}
\begin{center}
\begin{tabular}{@{}lccc@{}}
\toprule
 & Order 1 & Order 2 & Order 3\\\midrule
Five copies & $12345$ & $32541$ & $52143$\\
Eight copies & $12345678$ & $85327641$ & $65872143$\\
\bottomrule
\end{tabular}
\end{center}
For example, $4\to1$ has colour 2 in both graphs, and only
order 2 puts 4 before 1. Thus every edge between copies points forward in the indicated
order for $D_r$. A directed cycle would have to lie inside one
copy, which is impossible.

\begin{figure}[ht]
\centering
\begin{adjustbox}{max width=\linewidth}
\begin{tikzpicture}[font=\small,
 block/.style={circle,draw=ink,fill=white,inner sep=1pt,minimum size=6mm},
 one/.style={rust,line width=1.1pt,-{Stealth[length=5pt]}},
 two/.style={blue,line width=1.05pt,dashed,-{Stealth[length=5pt]}},
 three/.style={teal,line width=1.4pt,densely dotted,-{Stealth[length=5pt]}}]
\foreach \v/\x/\y/\typ in {4/0/1.5/A,2/4.6/1.5/\overline A,1/2.3/3/B_2,3/2.3/1.5/B_3,5/2.3/0/B_1}
 \node[block,label=above:{$\typ$}] (a\v) at (\x,\y) {\v};
\draw[one](a1)--(a2);\draw[one](a4)--(a5);
\draw[two](a4)--(a1);\draw[two](a3)--(a2);
\draw[three](a4)--(a3);\draw[three](a5)--(a2);
\begin{scope}[shift={(6.8,0)}]
\foreach \v/\x/\y/\typ/\pos in {1/0/3/B_2/above,2/3/3/\overline A/above,3/2/1.55/B_3/left,4/0/0/A/left,5/3.65/0.85/\overline A/above,6/6/0/\overline B_3/right,7/6/3/A/above,8/4.85/1.85/B_1/above}
 \node[block,label=\pos:{$\typ$}] (b\v) at (\x,\y) {\v};
\draw[one](b1)--(b2);\draw[one](b3)--(b5);\draw[one](b4)--(b6);\draw[one](b7)--(b8);
\draw[two](b3)--(b2);\draw[two](b4)--(b1);\draw[two](b7)--(b6);\draw[two](b8)--(b5);
\draw[three](b4)--(b3);\draw[three](b6)--(b5);\draw[three](b7)--(b2);
\end{scope}
\end{tikzpicture}
\end{adjustbox}
\caption{The constructions for $A(3q)$ and $B(2q)$. Each arrow
represents $q$ edges of colour 1 (solid), 2 (dashed) or 3 (dotted).}
\label{fig:join}
\end{figure}
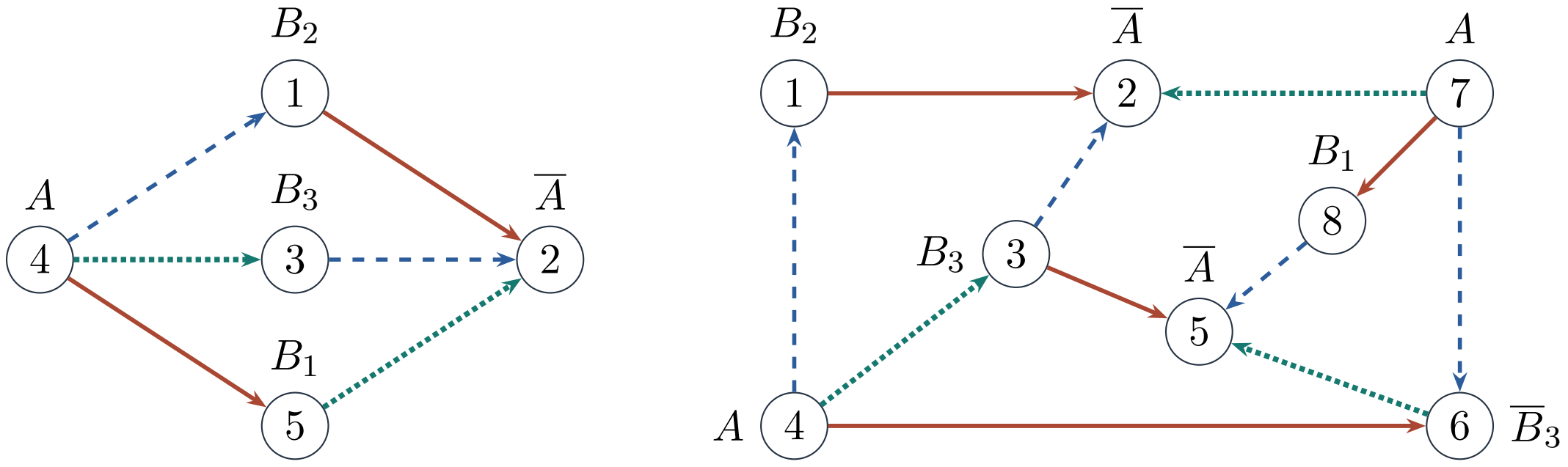

It suffices to count missing colours on the right. For every
colour, the number missing on the left exceeds that on the right
by $|L|-|R|$, since its edges form a matching.

In the first graph four copies contribute $q$ each to $|L|-|R|$
and one contributes $-q$. Every missing colour on the right is
filled. This gives type $A$ at $3q$.

In the second graph the difference is $(5-3)q=2q$.
Only copy 6, of type $\overline B_3$, has any colour missing on
the right after the joins. It receives colours 1 and 2, leaving
$2q$ vertices missing colour 3. Thus we have type $B_3$ at $2q$.
Interchanging colours 1 and 3 gives type $B_1$. Counting the copies
gives~\eqref{eq:two}.
\end{proof}

Let $\lambda=\log_2 5$. We give $B$ four times the weight of $A$
because $4+4\cdot4=4\cdot2^\lambda$. The other recurrence gives
$2+3\cdot4=14>3^\lambda$, since $5^3<2^7$ and $3^7<14^3$.

We prove $8A(n)\ge(n+1)^\lambda$ and $8B(n)\ge4(n+1)^\lambda$
together by induction. For $n=1$ use $A(1)=1$ and $B(1)\ge3$.
Also $8A(2)\ge32>3^\lambda$. For $n\ge2$ put
$p=\lfloor n/2\rfloor$ and, if $n\ge3$, $q=\lfloor n/3\rfloor$.
By monotonicity, \eqref{eq:two} and induction,
\[
 8B(n)\ge20(p+1)^\lambda\ge4(n+1)^\lambda,\qquad
 8A(n)\ge14(q+1)^\lambda\ge(n+1)^\lambda\quad(n\ge3).
\]
Here the shift by one ensures $2(p+1),3(q+1)\ge n+1$ whenever defined.
Taking logarithms in the bound on $A(n)$ and passing to the limit gives
$\alpha\ge\lambda>2.3$, since $5^{10}>2^{23}$.

\section{Matching-mimicking networks}\label{sec:mimic}

\noindent A \emph{matching-mimicking network} for $G$ with terminals $T$
is a graph $J$ containing $T$ such that for every $X\subseteq T$,
$J-X$ has a perfect matching if and only if $G-X$ does~\cite{EV}.

\begin{corollary}\label{cor:mimic}
Let $|T|=k\ge1$ and $m=2^{k-1}$. There is such a network $J$
with $|V(J)|\le 2k$ for $k\le2$ and
\[
 |V(J)|\le 2k+\frac{8^k(k^3-k)}{512}
              +2km^2(m-2)\log_2(2k) \qquad (k\ge3).
\]
\end{corollary}
\begin{proof}
Let $\mathcal F$ consist of all $X\subseteq T$ for which $G-X$
has a perfect matching. If $\mathcal F$ is empty, take $T$ and
one extra vertex, all isolated. Otherwise choose a network $J$
with the fewest vertices and, subject to this, the fewest edges.
It is simple and is itself a minimal support for $\mathcal F$,
since deleting edges cannot create a perfect matching.

Every nonterminal $v$ of degree at most two has only terminal neighbours.
Otherwise delete $v$ and a nonterminal neighbour $b$. If $v$ has
a second neighbour $a$, join $a$ to each former neighbour $z$ of
$b$ outside $\{v,a\}$ if $az$ is absent. For any $X\subseteq T$,
take a perfect matching of $J-X$. Drop $vb$ if present.
Otherwise replace $va,bz$ by $az$.
Conversely, replace a new edge $az$ by $va,bz$, or add $vb$ if
no new edge is used. All new edges meet $a$, so this gives a
smaller network, a contradiction.

For $X\in\mathcal F$, a perfect matching of $J-X$ pairs these
low-degree nonterminals with distinct terminals. Each remaining
nonterminal contributes at least one to $b(J)$. All sets in
$\mathcal F$ have the parity of $|V(G)|$, so
$|\mathcal F|\le m$. Theorem~\ref{thm:sets} gives
\[
 |V(J)|\le 2k+b(J)
 \le 2k+\binom m3\bigl(6k^3+48(k-1)\log_2(4k)\bigr)
 =O(k^3 8^k).
\]
If $k\le2$, then $m\le2$ and the binomial coefficient is zero,
which proves the asserted bound in this case.

Let $k\ge3$. Assign each nonterminal of degree at least three to a
triple $I$ of sets in $\mathcal F$ forcing three distinct edges at
that vertex, as in Lemma~\ref{lem:triples}. Every minimal support
for $I$ in $J$ retains these edges, so the vertex belongs to
$C_I$ by Lemma~\ref{lem:core}.
For $I=\{X_1,X_2,X_3\}$ let $D_{ij}=|X_i\triangle X_j|$ and
$D(I)=D_{12}D_{23}D_{31}$. Since $2p_{ij}(C_I)\le D_{ij}$ and
$d(C_I)\le y_I\le k$, summing~\eqref{eq:dcount} over nonempty
$C_I$ gives
\begin{equation}\label{eq:networksum}
 |V(J)|\le 2k+\tfrac34\sum_I D(I)+16\log_2(2k)\sum_I y_I.
\end{equation}

Extend both sums to all unordered triples of distinct sets among
the $m$ subsets of $T$ of the required parity. Prescribing membership
at one or two distinct terminals leaves $m/2$ or $m/4$ choices,
respectively, since a remaining terminal fixes the parity.

To sum $D(I)$, order the sets and choose terminals
$a\in X_1\triangle X_2$, $b\in X_2\triangle X_3$ and
$c\in X_3\triangle X_1$. They cannot all coincide. Fix any of the
$k^3-k$ remaining ordered triples $(a,b,c)$. By cyclic symmetry
assume $a\ne b$. Choose $X_1$ freely, then $X_3$ to differ from
$X_1$ at $c$. This leaves two prescribed memberships for $X_2$,
at $a$ and $b$. Hence there are $m(m/2)(m/4)$ choices, all with
distinct sets. Dividing by six gives $\sum_I D(I)=m^3(k^3-k)/48$.

Each terminal contributes to $y_I$ when exactly one or two sets
contain it, hence for $2(m/2)\binom{m/2}{2}$ triples.
Substituting $\sum_I y_I=km^2(m-2)/8$ and the product sum
into~\eqref{eq:networksum} proves the bound.
\end{proof}

\appendix

\section{Missing triples of paths}\label{sec:absent}

\noindent Each vertex determines a triple of two-colour paths.
By Lemma~\ref{lem:bip} different vertices give different triples.
To see why many triples are missing, we build the graph one
matching edge at a time. Once most paths in one family are long,
we bound how many more vertices the remaining paths can gain.

\begin{theorem}\label{thm:deficit}
For each positive integer $s$ let $d=\lfloor\sqrt{s/15}\rfloor$
and $D=d(24s^2/25-1)$. Then
\[
 s^3-A(s)\ge \frac{9D-6sd^2-7d^3}{5}.
\]
In particular,
$\displaystyle\liminf_{s\to\infty}\frac{s^3-A(s)}{s^{5/2}}
 \ge\frac{216}{125\sqrt{15}}>0.4461$.
\end{theorem}

\begin{proof}
Take a graph $G$ attaining $A(s)$ and put $F=s^3-|V(G)|$.
Each family consists of $s$ paths, so $F$ is the number of missing
triples. We may assume $d>0$, hence $s\ge15$.

Interchange the parts so that every left vertex has degree three.
In $D_1$ start with the $s$ right vertices missing colour 1.
Take the left vertices in the order induced by a topological
ordering of $D_1$. Place the right mate $v$ of each left vertex
$u$ immediately after $u$. This still gives a topological order.
Indeed, $u$ is the only in-neighbour of $v$, so moving $v$
forward to just after $u$ violates no arc. The other two
neighbours of $u$ occur earlier. Call the addition
of $u,v$ one step.

Look at colours 2 and 3. Call the $23$-paths of $G$ \emph{final paths}
and those in the graph so far \emph{pieces}. Initially there are
$s$ isolated vertices. Each step joins two pieces through $u$
and starts a new piece at $v$. The pieces joined are distinct,
since otherwise we get a cycle. Thus there are always $s$ pieces,
each with both ends in the right part. Several pieces may lie
on one final path. Also $u,v$ lie on different
final paths by Lemma~\ref{lem:bip}, since they share their $12$-
and $13$-paths.

Read a final path in the direction of $D_2$. A new right vertex
\emph{extends} it if it lies before the first or after the last
vertex already present. The first vertex does not count. A new
left vertex always lies between two earlier right vertices.

An extension at the last end lies on a $12$-path not seen before
on this final path. Otherwise an earlier vertex on both paths
would precede the new vertex in both $D_1$ and $D_2$, although
the $12$-path runs in opposite directions in these two orientations.
At the first end the same argument uses $D_3$ and the $13$-path.

\begin{claim}\label{cl:extensions}
If a final path already contains at least $s^2/25$ vertices and
has $e$ extensions still to come, it currently contains at most $s^2-3se/5$ vertices.
\end{claim}
\begin{claimproof}
Let $a,b$ count future extensions at the last and first ends.
They exclude $a$ distinct $12$-paths and $b$ distinct $13$-paths
from the present vertices. Each remaining pair gives at most one
vertex by Lemma~\ref{lem:bip}. Thus $s^2/25\le(s-a)(s-b)\le(s-e/2)^2$.
Since $e=a+b\le2s$, we get $e\le8s/5$, so $e^2/4\le2se/5$.
Expanding the square gives the claim.
\end{claimproof}

Stop when $s-d$ final paths first have at least $s^2/25$ vertices
each. This cannot hold initially since $(s-d)s^2/25>s$.
Fix $s-d$ such paths, including all that had reached the threshold
before the last step. Call the other $d$ paths \emph{selected}.
Each has at most $s^2/25+1$ vertices, since it gains at most one per step.

Let $E$ count later extensions of fixed paths and $T$ all later
vertices. At the stop the fixed paths contain at most
$(s-d)s^2-3sE/5$ vertices by Claim~\ref{cl:extensions}.
Hence $F\ge D+3sE/5-T$.

Consider consecutive steps after the stop. A path is \emph{old}
if present before this interval. All fixed paths are old.

\begin{claim}\label{cl:interval}
In an interval with $h\le d$ extensions of fixed paths, let $t$
count all new vertices and $r$ those on old selected paths.
Each final path gains at most $(2d+h)^2/4$ vertices, and
$t+2r\le 3d^3+6d^2h$.
\end{claim}
\begin{claimproof}
Let $x,y$ count the distinct $12$- and $13$-paths meeting the
interval. Each first meets it at a left vertex $u$, since each
new right vertex follows its colour 1 mate in the same step.
On a $12$-path the colour 2 neighbour of $u$ is earlier and hence
predates the interval. The same holds for colour 3 on a $13$-path.
This assigns each path an end of a piece present at the start.
The end specifies a right vertex and a missing colour, hence
at most one joining edge and one path. An isolated vertex has
two ends, one for each colour.

Reserve the two outermost ends on each fixed path, leaving $2d$
ends unreserved. To use a reserved end, $u$ must join it to an
earlier right vertex farther out on that side. The first such
vertex appeared during the interval and was an extension. Distinct
reserved ends give distinct extensions, since each extension has
a unique path and side.
Thus $x+y\le2d+h$. By Lemma~\ref{lem:bip}, each final path gains
at most $xy\le(2d+h)^2/4$ vertices, even if it meets the interval
in several pieces.

At most $d+h$ old paths gain vertices. Set aside
one piece per fixed path among the $s$ pieces present at the start
of the interval. Each old selected path uses one of the remaining
$d$ pieces. So does each fixed path with more than one piece.
On a fixed path starting with a single piece, all vertices between
the two ends are already present. Its first gain must be an extension.

Count the new vertices on old paths, then on selected paths, and
then on old selected paths. These three sums range over at most
$d+h$, $d$ and $d$ paths, respectively. A vertex on an old selected
path is counted three times and every other new vertex once. Hence
\[
 t+2r\le(3d+h)(2d+h)^2/4\le 3d^3+6d^2h ,
\]
since $7dh^2+h^3\le8d^2h$ for $0\le h\le d$.
\end{claimproof}

End an interval whenever the fixed paths have made $d$ more
extensions. Each step gives at most one extension. Include any remaining steps in a last interval. There are at
most $1+E/d$ intervals. Let $R$ be the sum of their counts $r$.
Summing the second bound in Claim~\ref{cl:interval} and using $d^2\le s/15$ gives
\[
 T+2R\le 3d^3+9d^2E\le3d^3+3sE/5,\qquad
 F\ge D+2R-3d^3 .
\]
For a selected path present at the stop, $R$ misses only the
vertices then present, at most $s^2/25+1$. For any other selected path,
$R$ misses only its first interval, with at most $9d^2/4\le s^2/25$
vertices by Claim~\ref{cl:interval}.

If we never stop, select $d$ paths below the threshold at the
end and take $R=0$. These paths have at most $ds^2/25$ vertices,
so $F\ge D$ and both conclusions hold.

Repeat with each colour first, obtaining $R_1,R_2,R_3$.
Then $2\sum_i R_i\le3F-3D+9d^3$. Exactly $s^3-(s-d)^3$ triples
contain a selected path. Each such triple that occurs accounts
for a vertex on at least one selected path. Thus
\[
 F\ge s^3-(s-d)^3-3d(s^2/25+1)-\sum_i R_i
   =3D-3sd^2+d^3-\sum_i R_i .
\]
Combining the inequalities gives $5F\ge9D-6sd^2-7d^3$.
Divide by $5s^{5/2}$ and use $d/\sqrt{s}\to1/\sqrt{15}$.
\end{proof}

\section{Deletion sets that are edge ends}\label{sec:special}

When every prescribed set is the pair of ends of an existing edge,
the branching bound can be sharpened independently of the general
estimate. Recall that a connected graph of order at least two is
\emph{matching covered} if every edge belongs to a perfect matching.
A subgraph is conformal when deleting its vertices leaves a perfect
matching.

We use the following result of de Carvalho and Little
\cite{CL14}. Any three distinct edges
of a matching covered graph lie in a conformal matching covered
subgraph that is an even cycle, a bisubdivision of $\Theta$, or
a bisubdivision of one of nine cubic graphs of order at most $16$.
Here $\Theta$ is the multigraph on two vertices with three parallel
edges. In particular, the subgraph has at most $16$ vertices of
degree at least three.

\begin{proposition}\label{prop:ends}
Let $H$ be a minimal support for $X_1,\ldots,X_t$. Suppose that,
for every $i$, there is an edge $e_i\in E(H)$ whose ends form
$X_i$. Then
\[
 b(H)\le16\binom t3.
\]
\end{proposition}

\begin{proof}
Adding $e_i$ to a perfect matching of $H-X_i$ gives a perfect
matching of $H$ containing $e_i$. Every edge of $H$ is forced
by some index and therefore belongs to a perfect matching of $H$.
Consequently every component of $H$ is matching covered.

Let $I$ be a three-element subset of $[t]$. We construct a spanning
subgraph $J_I$ with $n_{\ge3}(J_I)\le16$ such that, for each
$i\in I$, some perfect matching of $J_I$ contains $e_i$.
Mark the edges $e_i$, $i\in I$. In a component containing no
marked edge, take a perfect matching. In a component containing
one or two distinct marked edges, choose a perfect matching
containing each such edge and take the union of the matchings
chosen. Each subgraph obtained in these cases has maximum degree
at most two.

There is at most one component with three distinct marked edges.
In that component take a conformal matching covered subgraph
containing the three edges, as provided by the result above,
together with a perfect matching of the remaining vertices.
The union $J_I$ over all components has the stated properties.

For $i\in I$, deleting $e_i$ from a perfect matching of $J_I$
containing it gives a perfect matching of $J_I-X_i$. Hence $J_I$
contains every edge forced by an index in $I$. Assign each edge
of $H$ an index forcing it, as in Lemma~\ref{lem:triples}.
Each triple of edges at a vertex has distinct assigned indices,
and all three edges survive in the corresponding $J_I$.
Different triples at that vertex give different sets $I$. Thus
\[
 b(H)\le\sum_{|I|=3}n_{\ge3}(J_I)
       \le16\binom t3.\qedhere
\]
\end{proof}

The assumption $e_i\in E(H)$ is essential to this argument. Adding
an edge between the two vertices of $X_i$ when it is absent can
create new perfect matchings after deletion of another set $X_j$.

\subsection*{Conflict of interest}
The authors declare that they have no conflict of interest.

\subsection*{Data availability}
All constructions are given in the paper. No external datasets were used.

\subsection*{Declaration on the use of AI tools}
The authors used AI tools to assist in discussing proof strategies, checking proofs, and improving
the exposition. The authors take full responsibility for the mathematical arguments, results, and conclusions, all of which were carefully reviewed and verified by them.

\end{document}